\documentclass[12pt]{amsart}
\usepackage{amsmath,amssymb,amsthm}
\usepackage[margin=1in]{geometry}
\usepackage{tikz}
\usepackage{tikz-cd}
\usepackage{xcolor}
\usepackage{url}
\usepackage[colorlinks=true,pagebackref,citecolor=cyan,urlcolor=purple,linkcolor=blue]{hyperref} 
\usepackage{cleveref}

\usetikzlibrary{arrows}

\newcommand{\kk}{\Bbbk}
\newcommand{\C}{\mathcal{C}}
\newcommand{\D}{\mathcal{D}}
\newcommand{\A}{\mathbb{A}}
\newcommand{\N}{\mathbb{N}}
\newcommand{\Z}{\mathbb{Z}}
\newcommand{\E}{\mathcal{E}}
\DeclareMathOperator{\Ext}{Ext}
\DeclareMathOperator{\Hom}{Hom}
\DeclareMathOperator{\ind}{ind}
\DeclareMathOperator{\NO}{NO}
\DeclareMathOperator{\add}{add}
\DeclareMathOperator{\Spec}{Spec}
\newcommand{\Mod}{\operatorname{mod}}
\newcommand{\dimv}{\underline{\dim}\,}
\newcommand{\set}[1]{\mathopen{}\left\{#1\right\}\mathclose{}}

\theoremstyle{plain}
\newtheorem{maintheorem}{Theorem}

\newtheorem{theorem}{Theorem}[section]
\newtheorem{lemma}[theorem]{Lemma}
\newtheorem{proposition}[theorem]{Proposition}
\newtheorem{corollary}[theorem]{Corollary}
\newtheorem{theo}[theorem]{Theorem}
\crefname{theorem}{theorem}{theorems}
\crefname{lemma}{lemma}{lemmas}
\crefname{proposition}{proposition}{propositions}
\crefname{corollary}{corollary}{corollaries}
\Crefname{theorem}{Theorem}{Theorems}
\Crefname{lemma}{Lemma}{Lemmas}
\Crefname{proposition}{Proposition}{Propositions}
\Crefname{corollary}{Corollary}{Corollaries}

\theoremstyle{definition}
\newtheorem{definition}[theorem]{Definition}
\newtheorem{example}[theorem]{Example}

\newtheorem{remark}[theorem]{Remark}

\numberwithin{equation}{section}
\crefname{lemma}{lemma}{lemmas}
\Crefname{lemma}{Lemma}{Lemmas}
\crefname{proposition}{proposition}{propositions}
\Crefname{proposition}{Proposition}{Propositions}
\Crefname{remark}{Remark}{Remarks}
\begin{document}

\title{The number of ones in mesh friezes of type $E_7$}

\author{Eleonore Faber}
\address{
	Institut f\"ur Mathematik und Wissenschaftliches Rechnen,
	Universit\"at Graz,
	Heinrichstr.~36,
	A-8010 Graz, Austria and School of Mathematics, University of Leeds, LS2 9JT Leeds, UK
}
\email{eleonore.faber@uni-graz.at}

\author{Zahra Nazemian}
\address{Institut f\"ur Mathematik und Wissenschaftliches Rechnen,
	Universit\"at Graz,
	Heinrichstr.~36,
	A-8010 Graz, Austria}
\email{zahra.nazemian@uni-graz.at}


\begin{abstract}
We study mesh friezes on the cluster category of Dynkin type $E_7$. For such a frieze $F$ 
suppose that $\NO(F)$ is 
the number of indecomposable objects on which $F$ takes the value $1$.
We prove that $\NO(F)\in\{1,3,7\}$.  Along the way we use representation theoretic methods to describe the non-unitary mesh
friezes of types $D_6$ and $E_6$. 
\end{abstract}

\maketitle
\section{Introduction}\label{sec:intro}

Frieze patterns were introduced by Coxeter \cite{Cox71}. Conway and Coxeter showed that positive integral frieze patterns are in bijection with triangulations of polygons
\cite{CC73}. In the language of cluster algebras and cluster categories, frieze patterns are
the friezes of Dynkin type $A$, and the notion extends to every Dynkin diagram $\Delta$: a
\emph{mesh frieze} of type $\Delta$ is a function on the indecomposable objects of the cluster
category $\C(\Delta)$ \cite{BMRRT06} with values in the positive integers that satisfy the
mesh relations of the Auslander--Reiten quiver, see \cite{ARS10, morier-genoud}. 
A {mesh frieze} $F$ of type $\Delta$ can be represented as a finite array, see the array  \eqref{F} in 
\Cref{sec:background} below. 

 If $\Delta$ has $n$ vertices, a mesh frieze takes the value $1$ on
at most $n$ indecomposable objects \cite[Remark~5.4]{BFGST21}, and the mesh friezes for
which this bound is attained are called \emph{unitary}. Note that every cluster-tilting object $T$ of $\C(\Delta)$ gives a unitary mesh frieze, obtained by specialising all
cluster variables of the corresponding cluster to $1$ and it takes the value $1$ exactly on the
indecomposable summands of $T$. In type $A$ all mesh friezes are unitary, whereas non-unitary mesh friezes exist in the other Dynkin types, see e.~g.~\cite[Table 1]{GM22}.

For several years, it remained an open conjecture whether the number of mesh friezes of type \(E_7\) is exactly \(4400\). This conjecture was settled in \cite{Zha25}. Of these, \(4160\) are unitary, see \cite{FP16}. The conjecture was equivalent to asking whether every mesh frieze of type \(E_7\) has an entry equal to \(1\) at least at one indecomposable object, see \cite[Remark 6.21]{GM22}.

The number \(\NO(F)\) of indecomposable objects on which a mesh frieze \(F\) takes the value \(1\) is therefore a natural invariant for distinguishing unitary friezes from non-unitary ones. In this paper, we determine the possible values of this invariant in type \(E_7\) and obtain several periodicity results. Using a reduction technique, we relate this number to the study of mesh friezes of types \(D_6\) and \(E_6\), thereby also obtaining a complete understanding of mesh friezes of these types. Our main result is

\begin{maintheorem}\label{thm:main}
Let $F$ be a mesh frieze of type $E_7$. Then $\NO(F)\in\{1,3,7\}$.  In other words, a non-unitary mesh frieze of type $E_7$ takes the value
$1$ on exactly one or on exactly three indecomposable objects.
\end{maintheorem}

The strategy of the proof is as follows. Every mesh frieze of type $E_7$  has an entry equal to $1$.  If $F(M)=1$ for an indecomposable object $M$, then the  restriction of $F$ to the
reduction $\C(M)=M^{\perp}/(M)$, see  \cite{IY08, BFGST21} or \Cref{sec:reduction}, 
is a mesh frieze of a smaller type. With the knitting technique and Gabriel's theorem \cite[Theorem 8.12] {shif}, which establishes a correspondence between indecomposable modules over a Dynkin diagram and positive roots, we compare the numbers of ones (\Cref{prop:reduction-bound,prop:reduction}). To use this sort of reduction technique, we prove (see \Cref{lem:rows}) that a non-unitary mesh frieze of type $E_7$ has an entry equal to $1$ at one of the vertices $2$ or $7$ of \eqref{E7}, or equivalently, in row \(2\) or \(7\) of the corresponding array \eqref{F}. Removing these vertices from \eqref{E7} gives types $D_6$ and $E_6$, respectively, and we determine the non-unitary mesh friezes of types $D_6$ and $E_6$  (\Cref{sec:D6,sec:E6}). For this endeavor, we also define in \Cref{sec:D6} \emph{purely periodic} mesh friezes \eqref{F}, that is, if two distinct 
columns of \eqref{F} are equal, then \(F\) is called purely  periodic. In this case,  the smallest positive integer $p$ such that $F_{i,j+p}=F_{i,j}$ for all $i,j$ is called the \emph{pure period} of $F$. Our results here are summarized in: 
 
\begin{maintheorem}[\Cref{finalconcludeforD6}, \Cref{rem:D6zero} and \Cref{prop:E6}, \Cref{rem:E6zero}]
     There are exactly $23$ non-unitary  mesh friezes of type $D_6$. Of these, $21$ have $\mathrm{NO} (F) = 2$, the other two are of pure period $2$ and contain no ones. \\
For type $E_6$ all $35$ non-unitary mesh friezes have $\mathrm{NO}(F) =2$ and they can be associated to three different starting columns: two of the columns yield $14$ non-unitary mesh friezes each that are not purely periodic, and one of the columns yields $7$ non-unitary mesh friezes of pure period $7$.
\end{maintheorem}

If such an  \(F\) has at least one entry equal to \(1\), then the pure period of \(F\) must divide the integer \(P_\Delta\), the period of the frieze, see \Cref{lem:periodicity}. This allows us to avoid lengthy calculations in order to obtain columns of a mesh frieze. 
Besides this, a key tool throughout the whole paper, which is also used in \cite{Zha25}, is the correspondence between mesh friezes and a class of affine varieties, see \Cref{eq:XC} or \cite[Section 6.3]{dSG23}. Thus we are able to prove that \(\NO(F)\) for a mesh frieze of type $D_6$ is either zero or equal to \(2\), see \Cref{lem:D6} and \Cref{rem:D6zero}.

In \Cref{sec:E6} 
we use the knitting technique to prove a symmetry for mesh friezes of type $E_6$, see \Cref{lem:sym}. This shows that in a mesh frieze of type $E_6$, each indecomposable corresponds to exactly two entries 
and we explain their exact positions. Consequently, if $F$ is a non-unitary mesh frieze for $E_6$, then \(\NO(F) = 2\), however the number of ones 
in the array  \eqref{F} is equal to $4$, see \Cref{prop:E6} and \Cref{rem:E6zero}. \\

Our main motivation to study non-unitary mesh friezes of type $E_7$ is that this type does not yield $SL_3$-friezes, cf.~\cite{typed4, BFGST21}: there are only finitely many tame $SL_3$-friezes precisely when the width of these friezes is $2,3$ or $4$ and they are in bijection with mesh friezes of type $D_4$, $E_6$ and $E_8$ respectively. In particular, tame $SL_3$-friezes of width $(n-4)$ can be obtained from Grassmannians of type $Gr(3,n)$ for $n \geq 6$ since their entries correspond to certain Plücker coordinates, this is explained in detail in \cite{BFGST21}.
So we wanted to gain a deeper understanding of the structure of mesh friezes of type $E_7$. We also plan to further investigate non-unitary mesh friezes of type $E_8$ in forthcoming work.

Let us note that non-unitary mesh friezes are still rather mysterious: it is well-known by Conway and Coxeter's work that in Dynkin type $A$ there do not exist non-unitary friezes and also for extended type $A$ all friezes are unitary, see \cite{GunawanSchiffler}. However, for the other Dynkin types there do exist non-unitary friezes, first observed by Thomas in the Appendix to \cite{BaurMarsh} for type $D_4$ and in \cite{FP16} for the other types. Outside the ADE-classification, non-unitary friezes appear as Plücker friezes from Grassmannians \cite{BFGST21} and friezes coming from marked surfaces were studied in \cite{FeliksonTumarkin, CFGT}. It was shown that there exist non-unitary friezes on punctured marked surfaces with the exception of a once punctured digon or triangle, and a twice punctured monogon, see \cite[Cor.~3.12]{FeliksonTumarkin}. \\
 
The paper is organized as follows. In \Cref{sec:background} we recall the cluster category and the
definition of mesh friezes. In \Cref{sec:conventions} we fix our labeling of the Dynkin diagrams
and write down the mesh relations for those Dynkin diagram  that are needed,  explicitly. \Cref{sec:reduction} contains the reduction results.
The types $D_6$ and $E_6$ are treated in \Cref{sec:D6,sec:E6}, and \Cref{thm:main} is proved in
\Cref{sec:proof}.

\smallskip
\noindent\textbf{Conventions.} Throughout, $\kk$ is an algebraically closed field of
characteristic $0$. For a quiver $Q$ we denote by $\kk Q$ its path algebra. For a
finite-dimensional $\kk$-algebra $\Lambda$ we denote by $\Mod\text{-}\Lambda$ the category of
finitely generated right $\Lambda$-modules and by $\D^b(\Lambda)=\D^b(\Mod\text{-}\Lambda)$ its
bounded derived category.
\section{Background}\label{sec:background}

\subsection{The derived category}
When the finite dimensional $\kk$-algebra $\Lambda$ has finite global dimension, in particular when $\Lambda$ is hereditary, the
category $\D^b(\Lambda)$ has Auslander--Reiten triangles. If $\Lambda$ is hereditary, every
indecomposable object of $\D^b(\Lambda)$ is a shift of an indecomposable $\Lambda$-module
\cite[Section~4]{Hap87}. Every indecomposable object $Z$ lies in an Auslander--Reiten triangle
\[
\tau Z \longrightarrow Y \longrightarrow Z \longrightarrow \nu Z,
\]
which is unique up to isomorphism of triangles \cite[Section~4 (4.1, 4.3 and 4.6)]{Hap87}.
Here $\nu$ is the derived Nakayama functor, and the Auslander--Reiten translation is
$\tau=\nu[-1]$, where $[1]$ denotes the suspension functor and $\nu[-1]$ is shorthand for the composition functor $\nu \circ [-1]$.

If $Q$ is a Dynkin quiver and $\Lambda=\kk Q$, the Auslander--Reiten quiver of $\D^b(\Lambda)$ is
the translation quiver $\Z Q^{\mathrm{op}}$, where $Q^{\mathrm{op}}$ is the opposite quiver of $Q$
\cite[Section~5.6]{Hap87}. In particular, it depends only on the underlying Dynkin diagram of
$Q$, for more details, see \cite[Section~5.6, p.~54]{Hap87}.

For example, let $Q$ be the following orientation of the Dynkin diagram $E_7$, labelled as in
\eqref{E7} below:

\begin{center}
\begin{tikzpicture}[baseline={(current bounding box.center)}]
  \node (2) at (0,0) {$2$};
  \node (3) at (1.2,0) {$3$};
  \node (4) at (2.4,0) {$4$};
  \node (5) at (3.6,0) {$5$};
  \node (6) at (4.8,0) {$6$};
  \node (7) at (6.0,0) {$7$};
  \node (1) at (2.4,1.2) {$1$};
  \draw[->] (3) -- (2);
  \draw[->] (4) -- (3);
  \draw[->] (5) -- (4);
  \draw[->] (6) -- (5);
  \draw[->] (7) -- (6);
  \draw[->] (4) -- (1);
\end{tikzpicture}
\end{center}

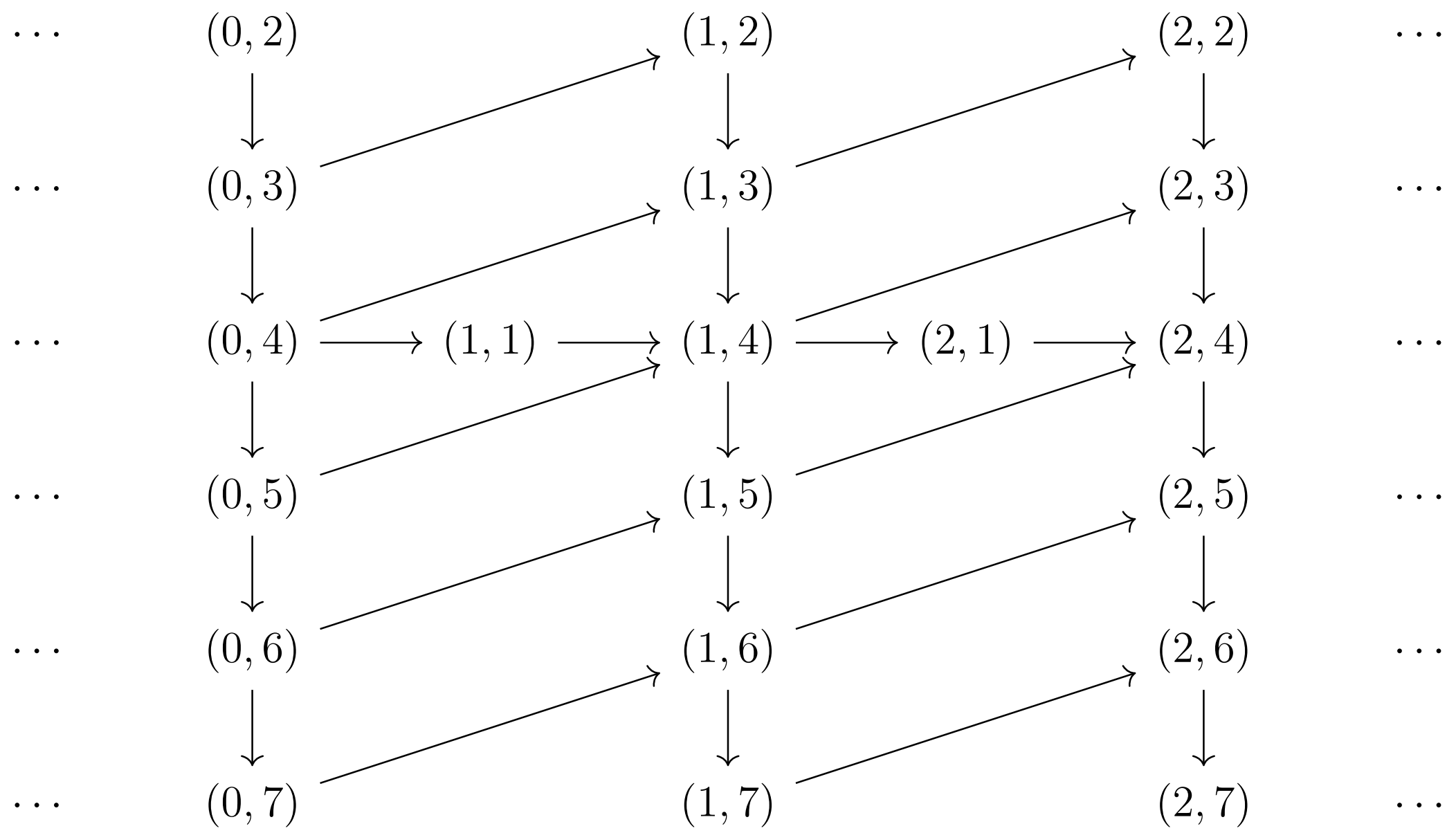
\begin{figure}[htbp]
\centering
\caption{AR-quiver of $\mathcal{D} ^b (\Lambda)$}
\label{fig:ARDER}
\vspace{0.6cm}
\begin{tikzcd}
 \cdots & {(0,2)} && {(1,2)} && {(2,2)} & \cdots \\
 \cdots & {(0,3)} && {(1,3)} && {(2,3)} & \cdots \\
 \cdots & {(0,4)} & {(1,1)} & {(1,4)} & {(2,1)} & {(2,4)} & \cdots \\
 \cdots & {(0,5)} && {(1,5)} && {(2,5)} & \cdots \\
 \cdots & {(0,6)} && {(1,6)} && {(2,6)} & \cdots \\
 \cdots & {(0,7)} && {(1,7)} && {(2,7)} & \cdots
\arrow[from=1-2, to=2-2]
\arrow[from=1-4, to=2-4]
\arrow[from=2-2, to=3-2]
\arrow[from=3-2, to=3-3]
\arrow[from=3-3, to=3-4]
\arrow[from=3-4, to=3-5]
\arrow[from=3-5, to=3-6]
\arrow[from=3-2, to=4-2]
\arrow[from=4-2, to=5-2]
\arrow[from=4-4, to=5-4]
\arrow[from=5-2, to=6-2]
\arrow[from=5-4, to=6-4]
\arrow[from=3-4, to=4-4]
\arrow[from=2-4, to=3-4]
\arrow[from=5-6, to=6-6]
\arrow[from=4-6, to=5-6]
\arrow[from=3-6, to=4-6]
\arrow[from=2-6, to=3-6]
\arrow[from=1-6, to=2-6]
\arrow[from=2-2, to=1-4] 
\arrow[from=3-2, to=2-4] 
\arrow[from=4-2, to=3-4] 
\arrow[from=5-2, to=4-4] 
\arrow[from=6-2, to=5-4] 
\arrow[from=2-4, to=1-6] 
\arrow[from=3-4, to=2-6] 
\arrow[from=4-4, to=3-6] 
\arrow[from=5-4, to=4-6] 
\arrow[from=6-4, to=5-6] 
\end{tikzcd}
\end{figure}

Then the Auslander--Reiten quiver of $\D^b(\kk Q)$ is shown in \Cref{fig:ARDER}, where the vertex
$(0,i)$ corresponds to the indecomposable projective module $P_i$, and
\[
\tau(i,m)=(i-1,m)\qquad\text{for all vertices } (i,m).
\]

\subsection{The cluster category}\label{subsection1}
The cluster category of a finite-dimensional hereditary algebra $\Lambda$ was introduced by Buan,
Marsh, Reineke, Reiten and Todorov \cite{BMRRT06} as the orbit category
\[
\C(\Lambda) := \D^b(\Lambda)/G,\qquad G:=\tau^{-1}[1].
\]
Its objects are the objects of $\D^b(\Lambda)$, and for objects $X,Y$ of $\D^b(\Lambda)$ with
images $\widetilde X,\widetilde Y$ in $\C(\Lambda)$,
\[
\Hom_{\C(\Lambda)}(\widetilde{X}, \widetilde{Y}) := \bigoplus_{i \in \Z} \Hom_{\D^b(\Lambda)}(G^i X, Y);
\]
only finitely many summands are non-zero. The cluster category is a Krull--Schmidt triangulated
category, the projection functor $\D^b(\Lambda)\to\C(\Lambda)$ is a triangle functor
\cite{Kel05}, and $\C(\Lambda)$ has Auslander--Reiten triangles, which are
induced by those of $\D^b(\Lambda)$. In particular, the Auslander--Reiten quiver of $\C(\Lambda)$ is
the quotient of the Auslander--Reiten quiver of $\D^b(\Lambda)$ by the automorphism induced by $G$
\cite[Proposition~1.3]{BMRRT06}. If $\Lambda=\kk Q$ we write $\C(Q)$, and if $Q$ is a Dynkin
quiver of type $\Delta$ we also write $\C(\Delta)$, since $\C(Q)$ does not depend on the
orientation of $Q$. We denote by $\ind\C$ the set of isomorphism classes of indecomposable objects
of $\C$. For a Dynkin quiver $Q$ with $n$ vertices,
\[
\ind\C(Q)=\ind(\Mod\text{-}\kk Q)\ \cup\ \{P_1[1],\dots,P_n[1]\}.
\]

\begin{figure}[htbp]
\centering
\caption{AR-quiver of $\mathcal{C}(E_7)$}
\label{fig:ARCE7}
\vspace{0.6cm}
\begin{tikzcd}
& {(0,2)} && {(1,2)} && {(2,2)} & \cdots & {(9,2)} & \\
& {(0,3)} && {(1,3)} && {(2,3)} & \cdots & {(9,3)} & \\
 {(0,1)} & {(0,4)} & {(1,1)} & {(1,4)} & {(2,1)} & {(2,4)} & \cdots & {(9,4)} &  \\
& {(0,5)} && {(1,5)} && {(2,5)} & \cdots & {(9,5)} & \\
& {(0,6)} && {(1,6)} && {(2,6)} & \cdots & {(9,6)} & \\
& {(0,7)} && {(1,7)} && {(2,7)} & \cdots & {(9,7)} &
\arrow[from=1-2, to=2-2]
\arrow[from=2-2, to=3-2]
\arrow[from=3-1, to=3-2]
\arrow[from=3-2, to=4-2]
\arrow[from=4-2, to=5-2]
\arrow[from=5-2, to=6-2]
\arrow[from=1-4, to=2-4]
\arrow[from=2-4, to=3-4]
\arrow[from=3-4, to=4-4]
\arrow[from=4-4, to=5-4]
\arrow[from=5-4, to=6-4]
\arrow[from=1-6, to=2-6]
\arrow[from=2-6, to=3-6]
\arrow[from=3-6, to=4-6]
\arrow[from=4-6, to=5-6]
\arrow[from=5-6, to=6-6]
\arrow[from=1-8, to=2-8]
\arrow[from=2-8, to=3-8]
\arrow[from=3-8, to=4-8]
\arrow[from=4-8, to=5-8]
\arrow[from=5-8, to=6-8]
\arrow[from=3-2, to=3-3]
\arrow[from=3-3, to=3-4]
\arrow[from=3-4, to=3-5]
\arrow[from=3-5, to=3-6]
\arrow[from=2-2, to=1-4]
\arrow[from=3-2, to=2-4]
\arrow[from=4-2, to=3-4]
\arrow[from=5-2, to=4-4]
\arrow[from=6-2, to=5-4]
\arrow[from=2-4, to=1-6]
\arrow[from=3-4, to=2-6]
\arrow[from=4-4, to=3-6]
\arrow[from=5-4, to=4-6]
\arrow[from=6-4, to=5-6]
\arrow[from=3-7, to=3-8]
\end{tikzcd}
\end{figure}
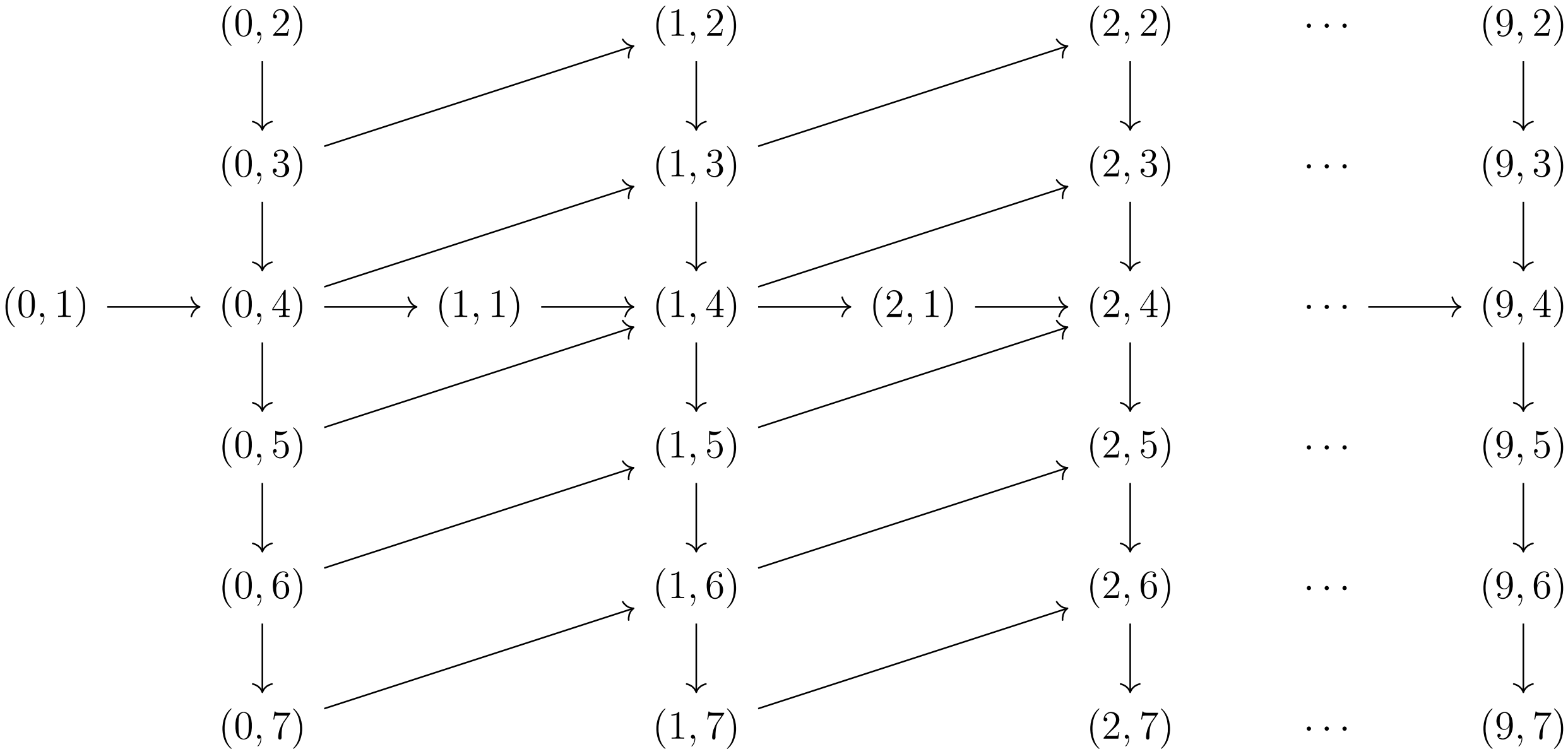

Let $\Delta$ be a simply laced Dynkin diagram with Coxeter number $h$. On the vertices of
$\Z\Delta$ the Nakayama functor acts as $\nu=\tau^{-(h-2)/2}\sigma$, where $\sigma$ is induced by
the diagram automorphism; 
it is the identity for $\Delta=E_7,E_8,D_{2t}$ and the non-trivial
diagram automorphism for $\Delta=E_6$ and $\Delta=D_{2t+1}$ (see \cite{Gab80, morier-genoud},  or 
 \cite[Section 3]{newoneadd}). Since $[1]=\tau^{-1}\nu$, we obtain
\begin{equation}\label{eq:G}
G=\tau^{-1}[1]=\tau^{-(h+2)/2}\sigma .
\end{equation}
For $E_7$ we have $h=18$, so $\nu(i,m)=(i+8,m)$, $[1](i,m)=(i+9,m)$ and
\[
G(i, m)=\tau^{-1}[1](i, m)=(i+10, m).
\]
This gives the explicit description of the Auslander--Reiten quiver of $\C(E_7)$ in
\Cref{fig:ARCE7}. In addition to the arrows drawn there, there are arrows
\[
(9,7)\to(0,6),\quad (9,6)\to(0,5),\quad (9,5)\to(0,4),\quad (9,4)\to(0,3),\quad
(9,3)\to(0,2),\quad (9,4)\to(0,1),
\]
since $(10,m)=(0,m)$ in $\C(E_7)$.

\subsection{Mesh friezes}

\begin{definition}\label{def:mesh}
Let $\C$ be the cluster category of a Dynkin quiver. A \emph{mesh frieze} on $\C$ is a function
\[
F \colon \ind \C \longrightarrow \Z_{\ge 1}
\]
such that
\[
F(X)\,F(\tau X) = \prod _{Y \to X} F(Y) + 1
\]
for every $X\in\ind\C$, where the product runs over all arrows $Y\to X$ of the Auslander--Reiten
quiver of $\C$. If $\C=\C(\Delta)$ we also speak of a \emph{mesh frieze of type $\Delta$}.
\end{definition}

Following the work of Fomin and Zelevinsky \cite{FZ03} (see also
\cite{ARS10} 
), mesh friezes of
Dynkin type $\Delta$ can be described in terms of the Cartan matrix $C=(c_{i,j})$ of $\Delta$. For a detailed discussion of Cartan matrices, see, for instance, \cite[(3.21)]{Nak23}). For simply laced
$\Delta$ the Cartan matrix depends only on the underlying graph and on the labelling of its
vertices by $1,\dots,n$. A mesh frieze of type $\Delta$ can be represented by an infinite array
$(F_{i,j})_{1\le i\le n,\ j\in\Z}$ of positive integers satisfying, for all $i$ and $j$,
\begin{equation}\label{eq:mesh}
F_{i, j} F_{i, j + 1}
        = 1 + \prod_{k = 1}^{i - 1} F_{k, j + 1}^{-c_{k, i}}
          \prod_{k = i + 1}^n F_{k, j}^{-c_{k, i}} .
\end{equation}
Here row $i$ is the $\tau$-orbit of the vertex $i$, and $F_{i,j+1}=F(\tau^{-1}X)$ if
$F_{i,j}=F(X)$. The array is periodic: by \eqref{eq:G} there is a positive integer
$P_\Delta$ with $F_{i,j+P_\Delta}=F_{i,j}$ for all $i,j$ and all mesh friezes of type $\Delta$.   
 The values of $P_\Delta$ used in this paper are listed in the following and also explained  in more detail in  \Cref{sec:conventions}.
 Hence $F$ is
determined by the $n\times P_\Delta$ array
\begin{equation}\tag{$F$}\label{F}
  \begin{tikzcd}[row sep=.015in, column sep = .1in]
    F_{1,1} & F_{1,2} & \cdots & F_{1,P_{\Delta}} \\
    F_{2,1} & F_{2,2} & \cdots & F_{2,P_{\Delta}} \\
    \vdots & \vdots & \ddots & \vdots \\
    F_{n,1} & F_{n,2} & \cdots  & F_{n,P_{\Delta}}
  \end{tikzcd}
\end{equation}
together with the relations \eqref{eq:mesh} for $1\le j\le P_\Delta$, where
$F_{i,P_\Delta+1}=F_{i,1}$. In fact, by \eqref{eq:mesh} each column of the array determines the
next one and the previous one, so $F$ is determined by any single column.

\begin{definition}\label{def:NO}
Let $F$ be a mesh frieze on $\C=\C(\Delta)$. We put
\[
\NO(F):=\#\{X\in\ind\C\;:\;F(X)=1\}.
\]
Here $\NO(F)$ stands for number of ones. The mesh frieze $F$ is called \emph{unitary} if $\NO(F)=n$ is the number of
vertices of $\Delta$. Recall that $\NO(F)\le n$ for every mesh frieze
\cite[Remark~5.4]{BFGST21}.
\end{definition}

Let $\Delta$ be a simply-laced Dynkin diagram with Cartan matrix $C(\Delta)$,
  simple roots $\alpha_1,\dots,\alpha_n$, and root system $\Phi(\Delta)$ (see
  \cite{Bourbaki, rootsystem1}). The positive roots
  $\Phi^+(\Delta)$ are expressed uniquely as non-negative integer combinations
  of the simple roots, and there is a unique highest root
  $\theta = \sum_{i=1}^n c_i\alpha_i$ bounding the coefficients of all positive
  roots. By Gabriel's theorem \cite{Gab80} or \cite [Theorem 8.12]{shif}, indecomposable modules over a
  Dynkin quiver $Q$ of type $\Delta$ 
  correspond to positive roots, with 
  the dimension vector
   $\dimv N := (d_1, \ldots ,d_n)$ 
  of a module $N$ giving 
  the coefficients in this expression.
In
  particular, the coefficient $c_k$ of $\alpha_k$ in $\theta$ bounds the $k$-th
  coordinate of any dimension vector of
any module $N$ denoted by $(\dimv N)_k:= d_k$. 

\begin{remark}\label[remark]{rem:counting}
One has to be careful when reading off $\NO(F)$ from an array as in \eqref{F}. As we mentioned in the above, see also \cite[Theorem 2.11 ]{morier-genoud},
$|\ind\C(\Delta)|=|\Phi^+(\Delta)|+n$, where $\Phi^+(\Delta)$ is the set of positive roots. For
the diagrams that play a role in this paper we have: 
\[
\begin{array}{c|c|c|c|c|c|c}
\Delta & n & |\Phi^+(\Delta)| & |\ind\C(\Delta)| & h(\Delta) & P_\Delta & n\cdot P_\Delta \\ \hline
D_5 & 5 & 20 & 25 & 8 &10 & 50\\
D_6 & 6 & 30 & 36 & 10 &6  & 36\\
E_6 & 6 & 36 & 42 & 12 &14 & 84\\
E_7 & 7 & 63 & 70  & 18 & 10 & 70\\
E_8 & 8 & 120 & 128 & 30 & 16 & 128
\end{array}
\]
For $D_6$, $E_7$ and $E_8$ the automorphism $\sigma$ in \eqref{eq:G} is trivial, and an array with
$P_\Delta$ consecutive columns contains every indecomposable object exactly once. For $D_5$ and
$E_6$, however, $\sigma$ is non-trivial, and an array with $P_\Delta$ consecutive columns contains
every indecomposable object exactly twice (see \Cref{lem:sym} for $E_6$). In these two cases
$\NO(F)$ is \emph{half} the number of entries equal to $1$ in $P_\Delta$ consecutive columns.  In particular, we get:
\[ P_\Delta=\begin{cases} \frac{h+2}{2} & \text{ if $\sigma$ is trivial, or } \\
h+2 & \text{ otherwise .}
\end{cases}
\]
\end{remark}

\begin{definition}\label{def:periodic}
Let $F$ be a mesh frieze of type $\Delta$, viewed as an array \eqref{F}. The mesh frieze $F$ is
called \emph{purely periodic} if two distinct columns among $1,\dots,P_\Delta$ of \eqref{F} coincide. In this
case,  the smallest positive integer $p$ such that $F_{i,j+p}=F_{i,j}$ for all $i,j$ is called the
\emph{pure period} of $F$. 
If
 $F$ is purely periodic and all its columns coincide, then its pure period is
 $p = 1$.  Otherwise,   $p<P_\Delta - 1$. 
\end{definition}

Every column \(s\) of \eqref{F} is the first column of a mesh frieze of type \(\Delta\), namely, the mesh frieze \(F'\) defined by \(F'_{i,1}=F_{i,s}\). We call such an \(F'\) an \emph{associated mesh frieze} of \(F\). Clearly, \(F\) has at most \(P_\Delta\) associated mesh friezes (including \(F\) itself), and fewer if \(F\) is purely periodic. Associated mesh friezes take the same values on corresponding objects up to a power of \(\tau\); in particular, they have the same number of entries equal to \(1\).

\section{Conventions and preliminary results}\label{sec:conventions}

In this section, we fix the labeling of the Dynkin diagrams that we need and write down the relations
\eqref{eq:mesh} explicitly. 

\subsection*{Type $E_8$} We label $E_8$ as follows:
\begin{equation}\tag{$E_8$}
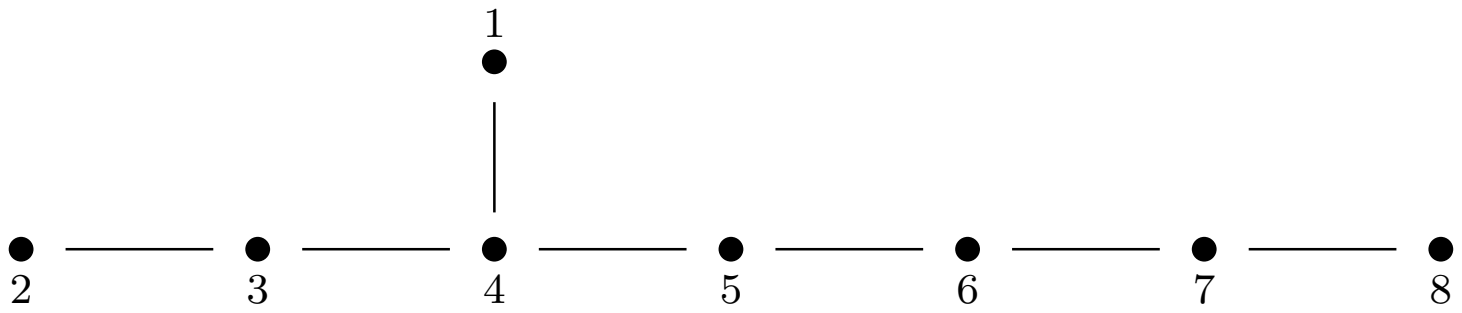
\label{E8}
      \begin{tikzcd}
          & & \overset{1}{\bullet} \arrow[d, dash] \\
          \underset{2}{\bullet} \arrow[r, dash] & \underset{3}{\bullet} \arrow[r, dash] & \underset{4}{\bullet} \arrow[r, dash] & \underset{5}{\bullet} \arrow[r, dash] & \underset{6}{\bullet} \arrow[r, dash] & \underset{7}{\bullet} \arrow[r, dash] & \underset{8}{\bullet}
      \end{tikzcd}
\end{equation}
Its Cartan matrix is
\[
C_{E_8} = \begin{bmatrix}
2 & 0 & 0 & -1 & 0 & 0 & 0 & 0 \\
0 & 2 & -1 & 0 & 0 & 0 & 0 & 0 \\
0 & -1 & 2 & -1 & 0 & 0 & 0 & 0 \\
-1 & 0 & -1 & 2 & -1 & 0 & 0 & 0 \\
0 & 0 & 0 & -1 & 2 & -1 & 0 & 0 \\
0 & 0 & 0 & 0 & -1 & 2 & -1 & 0 \\
0 & 0 & 0 & 0 & 0 & -1 & 2 & -1 \\
0 & 0 & 0 & 0 & 0 & 0 & -1 & 2
\end{bmatrix}.
\]
Here $h=30$ and $\sigma=\mathrm{id}$, so $G=\tau^{-16}$ and $P_{E_8}=16$. The relations
\eqref{eq:mesh} read
\begin{equation}\tag{$\mathrm{M}_{E_8}$}\label{FormulaE8}
\begin{array}{llll}
\text{(i)} & F_{1, j} F_{1, j + 1} = 1 + F_{4, j}, &
\text{(v)} & F_{5, j} F_{5, j + 1} = 1 + F_{4, j + 1} F_{6, j},\\
\text{(ii)} & F_{2, j} F_{2, j + 1} = 1 + F_{3, j}, &
\text{(vi)} & F_{6, j} F_{6, j + 1} = 1 + F_{5, j + 1} F_{7, j},\\
\text{(iii)} & F_{3, j} F_{3, j + 1} = 1 + F_{2, j + 1} F_{4, j}, &
\text{(vii)} & F_{7, j} F_{7, j + 1} = 1 + F_{6, j + 1} F_{8, j},\\
\text{(iv)} & F_{4, j} F_{4, j + 1} = 1 + F_{1, j + 1} F_{3, j + 1} F_{5, j}, &
\text{(viii)} & F_{8, j} F_{8, j + 1} = 1 + F_{7, j + 1},
\end{array}
\end{equation}
where $1 \leq j \leq 16$ and $F_{i, 17} = F_{i, 1}$.

\subsection*{Type $E_7$} Omitting the vertex $8$ of \eqref{E8} we obtain our labelling of $E_7$:
\begin{equation}\tag{$E_7$}
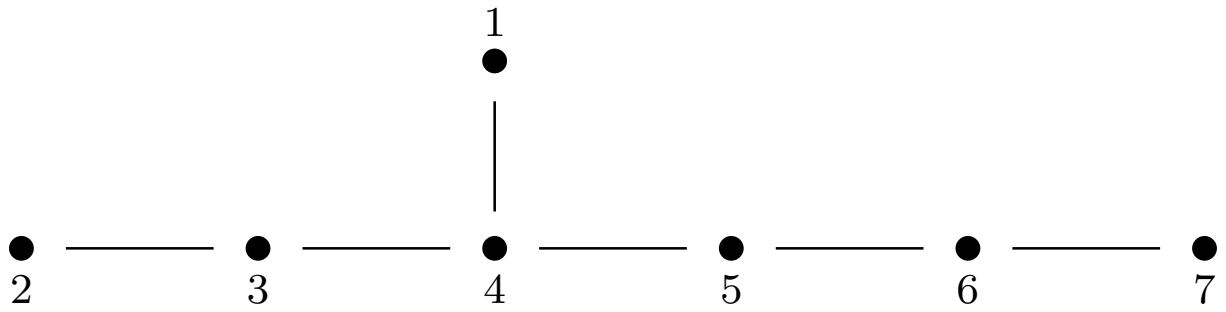
\label{E7}
        \begin{tikzcd}
            & & \overset{1}{\bullet} \arrow[d, dash] \\
            \underset{2}{\bullet} \arrow[r, dash] & \underset{3}{\bullet} \arrow[r, dash] & \underset{4}{\bullet} \arrow[r, dash] & \underset{5}{\bullet} \arrow[r, dash] & \underset{6}{\bullet} \arrow[r, dash] &
            \underset{7}{\bullet}
        \end{tikzcd}
\end{equation}
Its Cartan matrix $C_{E_7}$ is obtained from $C_{E_8}$ by deleting the last row and column.
Here $h=18$ and $\sigma=\mathrm{id}$, so $G=\tau^{-10}$ and $P_{E_7}=10$. The relations
\eqref{eq:mesh} read
\begin{equation}\tag{$\mathrm{M}_{E_7}$}\label{FormulaE7}
\begin{array}{llll}
\text{(i)} & F_{1, j} F_{1, j + 1} = 1 + F_{4, j}, &
\text{(v)} & F_{5, j} F_{5, j + 1} = 1 + F_{4, j + 1} F_{6, j},\\
\text{(ii)} & F_{2, j} F_{2, j + 1} = 1 + F_{3, j}, &
\text{(vi)} & F_{6, j} F_{6, j + 1} = 1 + F_{5, j + 1} F_{7, j},\\
\text{(iii)} & F_{3, j} F_{3, j + 1} = 1 + F_{2, j + 1} F_{4, j}, &
\text{(vii)} & F_{7, j} F_{7, j + 1} = 1 + F_{6, j + 1},\\
\text{(iv)} & F_{4, j} F_{4, j + 1} = 1 + F_{1, j + 1} F_{3, j + 1} F_{5, j}, & &
\end{array}
\end{equation}
where $1 \leq j \leq 10$ and $F_{i, 11} = F_{i, 1}$.

\subsection*{Type $D_6$} Omitting the vertex $2$ of \eqref{E7} and relabelling the vertices
$1,3,4,5,6,7$ as $1,2,3,4,5,6$ (preserving the order) we obtain our labelling of $D_6$:
\begin{equation}\tag{$D_6$}\label{D6}
        \begin{tikzcd}
            &  \overset{1}{\bullet} \arrow[d, dash]& \\
            \underset{2}{\bullet} \arrow[r, dash] & \underset{3}{\bullet} \arrow[r, dash] & \underset{4}{\bullet} \arrow[r, dash] & \underset{5}{\bullet} \arrow[r, dash] &
            \underset{6}{\bullet}
        \end{tikzcd}
\end{equation}
with Cartan matrix
\[
C_{D_6} = \begin{bmatrix}
2 & 0  & -1 & 0 & 0  & 0\\
0 & 2  & -1 & 0 & 0 & 0\\
-1 &  - 1  & 2 & -1 & 0 & 0\\
0 & 0  & -1 & 2 & -1  & 0\\
0 & 0  & 0 & -1 & 2 & -1 \\
0 & 0  & 0 & 0 & -1 & 2
\end{bmatrix}.
\]
Here $h=10$ and $\sigma=\mathrm{id}$, so $G=\tau^{-6}$ and $P_{D_6}=6$. The relations
\eqref{eq:mesh} read
\begin{equation}\tag{$\mathrm{M}_{D_6}$}\label{FormulaD6}
\begin{array}{llll}
\text{(i)} & F_{1, j} F_{1, j + 1} = 1 + F_{3, j}, &
\text{(iv)} & F_{4, j} F_{4, j + 1} = 1 + F_{3, j + 1} F_{5, j},\\
\text{(ii)} & F_{2, j} F_{2, j + 1} = 1 + F_{3, j}, &
\text{(v)} & F_{5, j} F_{5, j + 1} = 1 + F_{4, j + 1} F_{6, j},\\
\text{(iii)} & F_{3, j} F_{3, j + 1} = 1 + F_{1, j + 1} F_{2, j + 1} F_{4, j}, &
\text{(vi)} & F_{6, j} F_{6, j + 1} = 1 + F_{5, j + 1},
\end{array}
\end{equation}
where $1 \leq j \leq 6$ and $F_{i, 7} = F_{i, 1}$.

\subsection*{Type $E_6$} Omitting the vertex $7$ of \eqref{E7} we obtain our labelling of $E_6$:
\begin{equation}\tag{$E_6$}\label{E6}
        \begin{tikzcd}
            & & \overset{1}{\bullet} \arrow[d, dash] \\
            \underset{2}{\bullet} \arrow[r, dash] & \underset{3}{\bullet} \arrow[r, dash] & \underset{4}{\bullet} \arrow[r, dash] & \underset{5}{\bullet} \arrow[r, dash] & \underset{6}{\bullet}
        \end{tikzcd}
\end{equation}
Its Cartan matrix $C_{E_6}$ is obtained from $C_{E_8}$ by deleting the last two  rows and columns.
Here $h=12$ and $\sigma$ is the non-trivial automorphism of $E_6$, interchanging the vertices 6 and 2 and also 3 and 5 and fixing 1 and 4.   So $G=\tau^{-7}\sigma$ and
$P_{E_6}=14$; see  the proof of \Cref{lem:sym} for the explicit form of $G$. The relations \eqref{eq:mesh} read
\begin{equation}\tag{$\mathrm{M}_{E_6}$}\label{FormulaE6}
\begin{array}{llll}
\text{(i)} & F_{1, j} F_{1, j + 1} = 1 + F_{4, j}, &
\text{(iv)} & F_{4, j} F_{4, j + 1} = 1 + F_{1, j + 1} F_{3, j + 1} F_{5, j},\\
\text{(ii)} & F_{2, j} F_{2, j + 1} = 1 + F_{3, j}, &
\text{(v)} & F_{5, j} F_{5, j + 1} = 1 + F_{4, j + 1} F_{6, j},\\
\text{(iii)} & F_{3, j} F_{3, j + 1} = 1 + F_{2, j + 1} F_{4, j}, &
\text{(vi)} & F_{6, j} F_{6, j + 1} = 1 + F_{5, j + 1},
\end{array}
\end{equation}
where $1 \leq j \leq 14$ and $F_{i, 15} = F_{i, 1}$.

\subsection*{Type $D_5$} Omitting the vertex $6$ of \eqref{D6} we obtain our labelling of $D_5$:
\begin{equation}\tag{$D_5$}
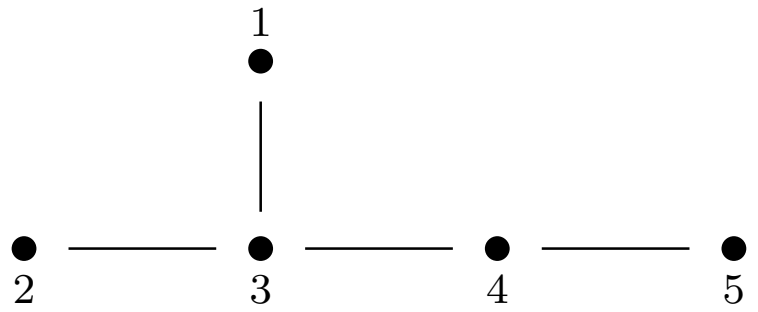
\label{D5}
        \begin{tikzcd}
            &  \overset{1}{\bullet} \arrow[d, dash] \\
            \underset{2}{\bullet} \arrow[r, dash] & \underset{3}{\bullet} \arrow[r, dash] & \underset{4}{\bullet} \arrow[r, dash] & \underset{5}{\bullet}
        \end{tikzcd}
\end{equation}
Its Cartan matrix $C_{D_5}$ is obtained from $C_{D_6}$ by deleting the last row and column. The
same diagram is obtained by omitting the vertex $2$ of \eqref{E6} and relabeling $1,3,4,5,6$ as
$1,2,3,4,5$. Here $h=8$ and $\sigma$ interchanges the vertices $1$ and $2$, so
$G=\tau^{-5}\sigma$ and $P_{D_5}=10$. More precisely, every mesh frieze of type $D_5$ satisfies
$F_{1,j+5}=F_{2,j}$, $F_{2,j+5}=F_{1,j}$ and $F_{i,j+5}=F_{i,j}$ for $i=3,4,5$. The relations
\eqref{eq:mesh} read
\begin{equation}\tag{$\mathrm{M}_{D_5}$}\label{FormulaD5}
\begin{array}{llll}
\text{(i)} & F_{1, j} F_{1, j + 1} = 1 + F_{3, j}, &
\text{(iv)} & F_{4, j} F_{4, j + 1} = 1 + F_{3, j + 1} F_{5, j},\\
\text{(ii)} & F_{2, j} F_{2, j + 1} = 1 + F_{3, j}, &
\text{(v)} & F_{5, j} F_{5, j + 1} = 1 + F_{4, j + 1}\\
\text{(iii)} & F_{3, j} F_{3, j + 1} = 1 + F_{1, j + 1} F_{2, j + 1} F_{4, j}, & &
\end{array}
\end{equation}
where $1 \leq j \leq 10$ and $F_{i, 11} = F_{i, 1}$.

\subsection*{Type $D_4$} Omitting the vertex $5$ of \eqref{D5} we obtain our labelling of $D_4$ and the relations
\eqref{eq:mesh} read:
\begin{equation}\tag{$\mathrm{M}_{D_4}$}\label{FormulaD4}
\begin{array}{llll}
\text{(i)} & F_{1, j} F_{1, j + 1} = 1 + F_{3, j}, &
\text{(iii)} & F_{3, j} F_{3, j + 1} = 1 + F_{1, j + 1} F_{2, j + 1} F_{4, j},\\
\text{(ii)} & F_{2, j} F_{2, j + 1} = 1 + F_{3, j}, &
\text{(iv)} & F_{4, j} F_{4, j + 1} = 1 + F_{3, j + 1}  
\end{array}
\end{equation}

\begin{lemma}\label[lemma]{lem:periodicity}
Let $F$ be a purely periodic mesh frieze of type $\Delta$ with pure period $p$. Then:
\begin{enumerate}
    \item[\textup{(i)}] $p$ divides $P_{\Delta}$;
    \item[\textup{(ii)}] no row of $F$ contains two consecutive entries equal to $1$. In
    particular, if $F_{i,j}=1$ for some $i,j$, then $p\neq 1$.
\end{enumerate}
\end{lemma}

\begin{proof}
(i) Write $P_\Delta=mp+k$ with integers $m\ge1$ and $0\le k<p$. Then
$F_{i,j}=F_{i,j+P_\Delta}=F_{i,j+k+mp}=F_{i,j+k}$ for all $i,j$, so $k=0$ by the minimality of $p$.

(ii) The right hand side of \eqref{eq:mesh} is at least $2$, since all entries are positive
integers. Hence $F_{i,j}F_{i,j+1}\ge2$, so $F_{i,j}$ and $F_{i,j+1}$ are not both equal to $1$.
This proves (ii). 
\end{proof}

\begin{remark}
The hypothesis $F_{i,j}=1$ in \Cref{lem:periodicity}\,(ii) cannot be omitted: the non-unitary
mesh frieze of type $D_4$ ( with the labeling obtained from \eqref{D5} by omitting the vertex $5$)
has constant rows,
\begin{equation}
\begin{tikzcd}[row sep=.015in, column sep=.1in]
2 & 2 & 2 & 2 \\
2 & 2 & 2 & 2 \\
3 & 3 & 3 & 3 \\
2 & 2 & 2 & 2
\end{tikzcd}
\tag{$D_4^{\mathrm{nu}}$}
\label{D4}
\end{equation}
so its pure period is $1$. Note that ``nu'' in $D_4^{\mathrm{nu}}$ denotes non-unitary.
\end{remark}

\begin{example}\label{ex:D6periodic}
Using  two times \cref{FormulaD6}, one can easily check that 
the following array is a mesh frieze of type $D_6$ of pure period $2$:
\[
\begin{tikzcd}[row sep=.015in, column sep = .1in]
2 &  3 & 2 &  3 & 2 &  3 \\
3 & 2 & 3 & 2 & 3 & 2 \\
5 & 5& 5 & 5 &5 & 5 \\
4 & 4 & 4 & 4 & 4 & 4 \\
3 & 3 & 3 & 3& 3 & 3 \\
2 & 2 & 2 & 2  & 2 & 2
\end{tikzcd}
\]
It has no entry equal to $1$. A non-unitary mesh frieze of type $D_6$ with  pure period $3$, which
does have entries equal to $1$, is given in \Cref{cor:D6}.
\end{example}

\section{Reduction and the number of ones}\label{sec:reduction}

\subsection{Mesh friezes as integral points}
We recall the following definitions from \cite{Zha25}.

\begin{definition}\label{def:frieze-polynomial}
Let $C = (c_{i,j})$ be the Cartan matrix of $\Delta$. For $i \in \{1, \ldots, n\}$, the $i$-th
\emph{lower bound $C$-frieze polynomial} is
\[
  f_{C, i}
    := x_i y_{i}
      - \prod_{j = 1}^{i - 1} x_j^{-c_{j, i}}
      - \prod_{j = i + 1}^n x_j^{-c_{j, i}}
      \in \Z[x_1, \ldots, x_n, y_1, \ldots, y_n].
\]
Let $R_{C} := \Z[x_1, \ldots, x_n, y_1, \ldots, y_n]/(f_{C, 1}, \ldots, f_{C, n})$ and
$X_{C} := \Spec(R_{C})$.
\end{definition}

The $n$-dimensional affine variety $X_C=X_\Delta$ is the zero locus
\begin{equation}\label{eq:XC}
    X_{C}
      = \set{(x, y) \in \A_{\mathbb{C}}^{2n} \;:\;
        f_{C, 1}(x, y) = \cdots = f_{C, n}(x, y) = 0} .
\end{equation}

There is a bijection between the set \(X_{\Delta}(\mathbb{N}) := X_{\Delta} \cap \mathbb{N}^{2n}\) and the set of mesh friezes of type \(\Delta\). This bijection maps each \((x_1, \ldots, x_n, y_1, \ldots, y_n) \in X_{\Delta}(\mathbb{N})\) to the mesh frieze \(F_x\) whose first column is given by
\[
(F_{1,1},\dots,F_{n,1})=(x_1,\dots,x_n)=x.
\]
See \cite[Section~6.3]{dSG23} and \cite[Proposition~2.4]{Zha25}.

Let \(k\) be a vertex of \(\Delta\) of degree one (i.e., incident to exactly one edge), and suppose that \(\Delta^{(k)}:=\Delta\setminus\{k\}\) is again a Dynkin diagram. Then
\[
X_{\Delta^{(k)}} \cong X_{\Delta} \cap \{y_k = 1\} \cong X_{\Delta} \cap \{x_k = 1\},
\]
see \cite[Proposition~2.6]{Zha25}. For instance, vertex \(8\) of \eqref{E8} has degree one. Therefore,
\begin{equation}\label{eq:XE7E8}
    X_{E_7} \cong X_{E_8} \cap \{y_8 = 1\} \cong X_{E_8} \cap \{x_8 = 1\}.
\end{equation}
Let us explain the isomorphisms in \Cref{eq:XE7E8} in more detail.  Since an empty product of numbers is  equal to  $1$, 
by \Cref{def:frieze-polynomial},
$X_{E_8}(\N)$ is the set of tuples
$(x_1,\ldots,x_8,y_1,\ldots,y_8)\in\N^{16}$ satisfying
\begin{equation} \label{eq:foreE8}
\begin{aligned}
  x_1 y_1 &= x_4 + 1, & x_2 y_2 &= x_3 + 1, & x_3 y_3 &= x_2 + x_4, & x_4 y_4 &= x_1 x_3 + x_5, \\
  x_5 y_5 &= x_4 + x_6, & x_6 y_6 &= x_5 + x_7, & x_7 y_7 &= x_6 + x_8, & x_8 y_8 &= x_7 + 1,
\end{aligned}
\end{equation}
and $X_{E_7}(\N)$ is the set of tuples $(x_1,\ldots,x_7,y_1,\ldots,y_7)\in\N^{14}$ satisfying
\begin{equation}\label{eq:foreE7}
\begin{aligned}
  x_1 y_1 &= x_4 + 1, & x_2 y_2 &= x_3 + 1, & x_3 y_3 &= x_2 + x_4, & x_4 y_4 &= x_1 x_3 + x_5, \\
  x_5 y_5 &= x_4 + x_6, & x_6 y_6 &= x_5 + x_7, & x_7 y_7 &= x_6 + 1 . & &
\end{aligned}
\end{equation}
Comparing \eqref{eq:foreE7} and \eqref{eq:foreE8}, we see that whenever we pick 
$(x_1, \ldots, x_7, 1, y_1, \ldots, y_8) \in X_{E_8}$, then 
$(x_1, \ldots, x_7, y_1, \ldots, y_7) \in X_{E_7}$; by \eqref{eq:XE7E8} all points of $X_{E_7}$
arise this way. Since $ x_8 y_8 = x_7 + 1$ in 
\eqref{eq:foreE8}, then clearly \Cref{eq:XE7E8}, 
gives us the isomorphism   $X_{E_7} (\N) \cong X_{E_8} (\N) \cap \{y_8 = 1\} \cong X_{E_8} (\N) \cap \{x_8 = 1\}.$ 
Thus the mesh friezes of type $E_7$ can be recovered from those of type $E_8$.
Similarly, deleting the vertex $2$ of \eqref{E7} relates $X_{E_7}$ with
$X_{D_6}$ and the vertex $7$ of  \eqref{E7}  relates $X_{E_6}$ and $X_{E_7}$.

\subsection{Reduction}
Let $F$ be a mesh frieze of type $\Delta$, where 
 $\Delta$ is a simply laced Dynkin diagram, 
and let $k$ be a vertex of $\Delta$.  We retain the conventions of  \Cref{sec:conventions}. We denote by
$T_1,\dots,T_n\in\ind\C(\Delta)$ the objects  corresponding to   the first column of the array \eqref{F}, so that
$F(T_i)=F_{i,1}$, and we put $M:=T_k$ for some $k \in \{1, \ldots, n\}$. The goal of this subsection is proving \Cref{prop:reduction} and 
 throughout, we assume that
  the first column of \eqref{F} corresponds to  shifted
projective modules, so that $M=P_k[1]$. Recall that  two associated mesh friezes have the same number of entries equal to $1$. 

Let
\[
M^{\perp}=\{\,Y\in\C(\Delta)\mid \Ext^1_{\C(\Delta)}(M,Y)=0\,\},\qquad \C(M)=M^{\perp}/(M),
\]
where $(M)$ is the ideal of morphisms in $M^{\perp}$ that factor through $\add M$; see
\cite{IY08} and \cite[Section~5.1]{BFGST21}. Since  every object  of $\ind\C(\Delta)$ is rigid, $M\in M^\perp$,
and the indecomposable objects of $\C(M)$ are the indecomposable objects of $M^\perp$ other than
$M$. Hence there is a disjoint union
\begin{equation}\label{eq:partition}
\ind\C(\Delta)=\{M\}\ \sqcup\ \ind\C(M)\ \sqcup\ \E_M,\qquad
\E_M:=\{N\in\ind\C(\Delta):\Ext^1_{\C(\Delta)}(M,N)\neq0\}.
\end{equation}
Let $\Delta':=\Delta\setminus\{k\}$ be again a Dynkin diagram.    We label the vertices of $\Delta'$ by
$1,\dots,k-1,k+1,\dots,n$ (equivalently, by $1,\dots,n-1$ preserving the order), so that
\eqref{eq:mesh} makes sense for $\Delta'$.

\begin{proposition}\label[proposition]{prop:reduction-bound} 
Keeping the above notations, let $F$ be a mesh frieze of type $\Delta$ with $F_{k,1}=1$, and let $x'$ be the column obtained
from the first column of $F$ by deleting the entry $F_{k,1}$. Then:
\begin{enumerate}
\item[\textup{(i)}] $\C(M)\simeq\C(\Delta')$, and the restriction of $F$ to $\ind\C(M)$ is the mesh
frieze $F'$ of type $\Delta'$ with a  column $x'$;
\item[\textup{(ii)}] $\NO(F)=1+\NO(F')+\#\{N\in\E_M:\ F(N)=1\}$; in particular,
$\NO(F)\ge 1+\NO(F')$.
\end{enumerate}
\end{proposition}

\begin{proof}
(i)  
 By \cite[Propositions~5.1 and~5.3]{BFGST21}, we have 
$\C(M)\simeq\C(\Delta')$ and the restriction of $F$ to $\C(M)$ is a mesh frieze on $\C(M)$. 
The objects $T_1,\dots,T_n$ form a slice of the Auslander--Reiten quiver  $\C(\Delta)$ and 
since $ T_1, \cdots T_{k-1}, T_{k + 1}, \cdots T_n$ are in $\C(M)$,  see \cite[Section~1, Page 4 and Proposition 1.5]{BMRRT06}, they are 
also a 
slice of the Auslander--Reiten quiver in $\C(\Delta')$. 
This proves (i).

(ii) This follows from 
\eqref{eq:partition} and Part  (i).
\end{proof}

\begin{proposition}\label[proposition]{prop:reduction}
Assuming the conditions of  \Cref{prop:reduction-bound}, and recalling that  $ F_{k, 1} = 1 = F(M)$, suppose  that one of the following holds:
\begin{enumerate}
\item[\textup{(a)}] the coefficient of the simple root $\alpha_k$ in the highest root $\theta$ of
$\Delta$ is $1$; or
\item[\textup{(b)}] $\Delta=E_7$ and $k=2$.
\end{enumerate}
Then $F(N)\ge2$ for every $N\in\E_M$, and hence
\[
\NO(F)=\NO(F')+1 .
\]
In particular, this holds for $\Delta=E_7$ and $k\in\{2,7\}$, for $\Delta=E_6$ and $k\in\{2,6\}$,
and for $\Delta=D_6$ and $k=6$.
\end{proposition}

\begin{proof}
Write $\C=\C(\Delta)$.  Every indecomposable object of $\C$ is either a
$\kk Q$-module or of the form $P_j[1]$. Moreover $\Ext^1_\C(P_k[1],P_j[1])=0$, and for a module $N$ 
\[
\begin{aligned}
\dim \Ext^1_{\C}(P_k[1],N)
  &= \dim \Ext^1_{\D^b(\Lambda)}(P_k[1],N)
   = \dim \Hom_{\D^b(\Lambda)}(P_k[1],N[1]) \\
  &= \dim \Hom_{\D^b(\Lambda)}(P_k,N)
   = \dim \Hom_{\kk Q}(P_k,N)
   = (\dimv N)_k .
\end{aligned}
\]
Here the first equality follows from \cite[Section~1]{BMRRT06}; see also \Cref{subsection1}.  
By Gabriel's theorem, $\dimv N$ is a positive root, so its $k$-th coordinate is at most the
coefficient of $\alpha_k$ in $\theta$. Hence in case (a) we have $\dim\Ext^1_\C(M,N)=1$ for every $N\in\E_M$.  With our notation from  
\Cref{sec:conventions}, we can use 
\cite [Table 2, page 66]{rootsystem1} to see that:

\begin{equation}\tag{Highest root}\label{maxim}
\begin{aligned}
\theta_{E_7} &=
2\alpha_1+2\alpha_2+3\alpha_3+4\alpha_4
+3\alpha_5+2\alpha_6+\alpha_7,\\
\theta_{E_6} &=
2\alpha_1+\alpha_2+2\alpha_3+3\alpha_4
+2\alpha_5+\alpha_6,\\
\theta_{D_6} &=
\alpha_1+\alpha_2+2\alpha_3+2\alpha_4
+2\alpha_5+\alpha_6.
\end{aligned}
\end{equation}

In case (b), since 
the  coefficient of $ \alpha_2$ in 
$\theta_{E_7}$ is equal to $2$, we have 
$\dim\Ext^1_\C(M,N)\in\{1,2\}$ for $N\in\E_M$. 
Because of the relation of Mesh frieze, we are using the following orientation for $E_7:$

{\small   
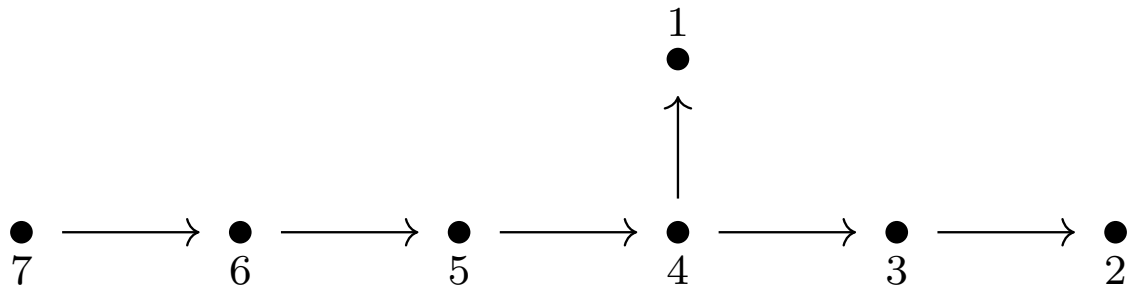
\hspace{4cm}    \begin{tikzcd}
          &  & & \overset{1}{\bullet}  \\
            \underset{7}{\bullet} \arrow[r, ->] & \underset{6}{\bullet} \arrow[r, ->] & \underset{5}{\bullet} \arrow[r, ->] & \underset{4}{\bullet} \arrow[r, ->] \arrow[u, ->]& \underset{3}{\bullet} \arrow[r, ->] &
            \underset{2}{\bullet}
        \end{tikzcd} }

 We  have 
\[
\dimv P_1=e_1,\quad \dimv P_2=e_2,\quad \dimv P_3=e_2+e_3,\quad \dimv P_4=e_1+e_2+e_3+e_4,
\]
\[
\dimv P_5=\dimv P_4+e_5,\quad \dimv P_6=\dimv P_5+e_6, \quad \dimv P_7=\dimv P_6+e_7 .
\]

Knitting (using the relation  that $\dimv(j+1,m)=\sum_{(j',k')\to(j+1,m)}\dimv(j',k')-\dimv(j,m)$
) gives the values of
$\dim\Ext^1_\C(M,X)$ for the objects $X$ of a $10$-column array of type $E_7$ whose first column
contains $M$ in row $2$ (the entry $M$ marks $M$ itself):
\[
\begin{array}{cccccccccc}
0&0&1&0&1&1&0&1&0&0\\
M&1&0&0&1&0&1&0&0&1\\
0&1&0&1&1&1&1&0&1&0\\
0&1&1&1&\mathbf{2}&1&1&1&0&0\\
0&1&1&1&1&1&1&0&0&0\\
0&1&1&0&1&1&0&0&0&0\\
0&1&0&0&1&0&0&0&0&0
\end{array}
\]
So there is exactly one object $N_0\in\E_M$ with $\dim\Ext^1_\C(M,N_0)=2$, namely the object in
position $(4,5)$, which is the module with $\dimv N_0=\theta_{E_7}$. Every other $N\in\E_M$ satisfies
$\dim\Ext^1_\C(M,N)=1$. (The $36$ zeros correspond to the objects of $\C(M)$, and
$|\E_M|=33$.)

\smallskip
\begin{itemize}
    \item[(a)]
    In this case, we observe that
    \[
    \dim\Ext^1_\C(M,N)=1
    \]
    for every $N\in\E_M$.
    Therefore, there is a unique non-split triangle
    \[
    M\to B\to N\to M[1].
    \]
    Hence, recalling that $F(M)=1$, we obtain
    \[
    F(N)=F(M)\,F(N)=F(B)+1\geq 2.
    \]
    This proves that $F(N)>1$ for every $N\in\E_M$.
    Now \Cref{prop:reduction-bound}\,(ii) proves the proposition in case (a), namely,
    $\NO(F)=\NO(F')+1$.
    In particular, the proposition holds when $\Delta=E_7$ and $k=7$,
    when $\Delta=E_6$ and $k\in\{2,6\}$, and when $\Delta=D_6$ and $k=6$.

    \item[(b)]
    We have
    \[
    \dim\Ext^1_\C(M,N)\in\{1,2\}
    \]
    for every $N\in\E_M$.
    If $\dim\Ext^1_\C(M,N)=1$, then, as in case (a), we obtain
    $F(N)>1$.
    It remains to prove that $F(N_0)>1$.

    As shown in \cite[Corollary 5.8]{BFGST21}, the branch vertices
    of $\Delta=E_7$, as well as their neighbors, cannot be assigned
    the value $1$ in the mesh frieze.
    Since vertex $4$ is a branch vertex of $\Delta=E_7$ and $N_0$
    corresponds to vertex $4$, we conclude that $F(N_0)>1$.
    The claim  $\NO(F)=\NO(F')+1$ now follows from \Cref{prop:reduction-bound}\,(ii).
\end{itemize}
\end{proof}

\begin{example}\label{ex:E7E6}
Consider the mesh frieze of type $E_7$ with first column $(2,1,2,7,3,2,1)^T$:
\[
\begin{array}{cccccccccc}
2 & 4 & 5 & 5 & 4 & 13 & 2 & 7 & 2 & 4 \\
1 & 3 & 4 & 2 & 4 & 3  & 5 & 2 & 2 & 5 \\
2 & 11 & 7 & 7 & 11 & 14 & 9 & 3 & 9 & 4 \\
7 & 19 & 24 & 19 & 51 & 25 & 13 & 13 & 7 & 7 \\
3 & 13 & 13 & 22 & 7 & 18 & 8 & 5 & 3 & 12 \\
2 & 7 & 15 & 3 & 5 & 11 & 3 & 2 & 5 & 5 \\
1 & 8 & 2 & 2 & 3 & 4 & 1 & 3 & 2 & 3
\end{array}
\]
It has three entries equal to $1$, so $\NO(F)=3$, we also refer to \cite{NazemianGitHubE6}.  Deleting the last entry of the first column we
obtain the mesh frieze of type $E_6$ with first column $(2,1,2,7,3,2)^T$:
\[
\begin{array}{cccccccccccccc}
2 & 4 & 5 & 5 & 4 & 2 & 2 & 2 & 4 & 5 & 5 & 4 & 2 & 2 \\
1 & 3 & 4 & 2 & 4 & 3 & 1 & 3 & 2 & 2 & 7 & 2 & 2 & 3 \\
2 & 11 & 7 & 7 & 11 & 2 & 2 & 5 & 3 & 13 & 13 & 3 & 5 & 2 \\
7 & 19 & 24 & 19 & 7 & 3 & 3 & 7 & 19 & 24 & 19 & 7 & 3 & 3 \\
3 & 13 & 13 & 3 & 5 & 2 & 2 & 11 & 7 & 7 & 11 & 2 & 2 & 5 \\
2 & 7 & 2 & 2 & 3 & 1 & 3 & 4 & 2 & 4 & 3 & 1 & 3 & 2
\end{array}
\]
This array of $14=P_{E_6}$ columns has four entries equal to $1$, in the positions $(2,1)$,
$(6,6)$, $(2,7)$ and $(6,12)$. By \Cref{lem:sym}, $F_{6,j+5}=F_{2,j}$ for all $j$, and the two
positions in this identity carry the same indecomposable object of $\C(E_6)$, see proof of \Cref{lem:sym}. Hence $(2,1)$ and
$(6,6)$ give the same object, and so do $(2,7)$ and $(6,12)$. Thus the mesh frieze of type $E_6$
takes the value $1$ on exactly two objects, and $3=2+1$, in accordance with
\Cref{prop:reduction} and \Cref{rem:counting}.
\end{example}

\section{Mesh friezes of type $D_6$}\label{sec:D6}

We first recall the non-unitary mesh friezes of types $D_4$ and $D_5$.

\begin{lemma}\label[lemma]{lem:D4D5}
\begin{itemize}
\item[(i)] The array \eqref{D4} 
is the unique non-unitary mesh frieze of 
type $D_4$; it
has no entry equal to $1$.
\item[\textup{(ii)}] The non-unitary mesh friezes of type $D_5$ are exactly the five associated
mesh friezes of
\begin{equation}\tag{$D_5^{\mathrm{nu}}$}\label{D5nu}
\begin{tikzcd}[row sep=.015in, column sep=.1in]
2 & 2 & 2 & 2 & 4 & 2 & 2 & 2 & 2 & 4\\
2 & 2 & 2 & 2 & 4 & 2 & 2 & 2 & 2 & 4\\
3 & 3 & 3 & 7 & 7 & 3 & 3 & 3 & 7 & 7 \\
2 & 2 & 5 & 3 & 5 & 2 & 2 & 5 & 3 & 5\\
1 & 3 & 2 & 2 & 3 & 1 & 3 & 2 & 2 & 3
\end{tikzcd}
\end{equation}
Each of them takes the value $1$ on exactly one indecomposable object.
\end{itemize}
\end{lemma}

\begin{proof}
 Morier-Genoud, Ovsienko, and Tabachnikov \cite{typed4} proved that
there are 51 friezes
in  type $D_4$. There are also   $187$ of type $D_5$,
and the numbers of non-unitary mesh friezes of types $D_4$ and $D_5$ are $50$ and $182$, respectively
\cite{FZ03}. Hence there are exactly one and exactly five non-unitary mesh friezes of
types $D_4$ and $D_5$, respectively.
\end{proof}

We denote the first five distinct  columns of \eqref{D5nu} by $z_1,\dots,z_5$:
\begin{align*}
z_1 & =(2,2,3,2,1)^T,\ \ z_2=(2,2,3,2,3)^T,\ \ z_3=(2,2,3,5,2)^T,\\  
z_4 & =(2,2,7,3,2)^T,\ \
z_5=(4,4,7,5,3)^T .
\end{align*}

The following consequence of \Cref{prop:reduction-bound} is used several times.

\begin{lemma}\label[lemma]{lem:D6}
Let $F$ be a non-unitary mesh frieze of type $D_6$ that has an entry equal to $1$. Then:
\begin{enumerate}
\item[\textup{(i)}] Every entry of $F$ equal to $1$ lies in row $5$ or in row $6$.
\item[\textup{(ii)}] If $F_{5,1}=1$, then $F_{6,1}\in\{1,2\}$; if moreover $F_{6,1}=2$, then
$F_{6,6}=1$. In particular, $F$ has an entry equal to $1$ in row $6$.
\item[\textup{(iii)}] $F$ is associated to a mesh frieze whose first column
is obtained by appending one $1$ to one of the vectors
$z_1,\dots,z_5$, and $\NO(F)=2$.
\end{enumerate}
\end{lemma}

\begin{proof}
(i) This is 
\cite[Corollary~5.8]{BFGST21}, indeed every other vertex of $D_6$ is either a branch or a neighbor of a branch.

(ii) Suppose that $F_{5,1}=1$. By \cref{FormulaD6}\,(v) and (vi) we have
$F_{5,2}=1+F_{4,2}F_{6,1}$ and $F_{6,1}F_{6,2}=1+F_{5,2}$, hence
\[
F_{6,1}F_{6,2}=2+F_{4,2}F_{6,1},
\]
so $F_{6,1}$ divides $2$. If $F_{6,1}=2$, then \cref{FormulaD6}\,(vi) for $j=6$ gives
$F_{6,6}F_{6,1}=1+F_{5,1}=2$, so $F_{6,6}=1$. \\
Together with part (i), this shows that if $F$ is a non-unitary mesh frieze of type $D_6$ with an entry equal to $1$, then it has an entry equal to $1$ in the sixth row.

(iii)  Using the second part, we may assume, up to associatedness of mesh friezes, that $F_{6,1}=1$ and let $F'$ be the mesh frieze of type $D_5$ whose first column is obtained
by deleting $F_{6,1}$. Since $\alpha_6$ has coefficient $1$ in $\theta_{D_6}$, see \Cref{maxim},
\Cref{prop:reduction} gives $\NO(F)=\NO(F')+1$. As $F$ is not unitary, neither is $F'$, so by
\Cref{lem:D4D5}\,(ii) the first column of $F'$ is one of $z_1,\dots,z_5$ and $\NO(F')=1$.
\end{proof}

\begin{theo} \label{finalconcludeforD6}
Let $F$ be a non-unitary mesh frieze of type $D_6$ that has an entry equal to $1$. Then:
\begin{itemize}
\item [(i)]
If $F_{5, 1} = 1$, then $F$ is not purely  periodic. Moreover, up to associatedness, there are  only two such $F$. 

\item [(ii)]
If $F_{6,1} = 1 = F_{6,j}$, for some $j \neq 1$,  then, if $j = 3$, $F$ is purely  periodic; otherwise, $j = 4$.

\end{itemize}
\end{theo}
\begin{proof}
\begin{itemize}
\item [(i)] Let  $F_{5, 1} = 1$. 
Using Lemma  \ref{lem:D6} (ii), first suppose that  $F_{6,1}=1 = F_{5,1}$, then, by deleting $F_{6,1}$ and $ F_{5,1}$, the first column of \eqref{F}  gives us the unique mesh frieze of $D_4$, that is \eqref{D4}, see  part (i) of \Cref{lem:D4D5}.
Therefore, such an $F$ is also unique. Note that, since $\mathrm{NO}(F)=2$, $F$ cannot be purely  periodic, and consequently $F$ is associated to exactly six distinct mesh friezes.
Now using Lemma  \ref{lem:D6} (ii), it remains to suppose that 
$F_{5,1}=1$  and $F_{6,1}=2$. In this case, we have  $F_{6,6}=1$, by  \Cref{lem:D6} (ii). Since $\mathrm{NO}(F)=2$, this proves that $F$ cannot be purely  periodic. We now  show that, up to associatedness, there is  maximum one such mesh frieze.
   To see this, due to uniqueness of  \eqref{D4}, we   need to check that  if $
(F_{1,1},F_{2,1},F_{3,1},F_{4,1},1,2,y_1,\ldots,y_6)\in X_{D_6},$
then 
\[
(F_{1,1},F_{2,1},F_{3,1},F_{4,1},y_1,\ldots,y_4)\in X_{D_4}.
\]
Let \[
(F_{1,1},F_{2,1},F_{3,1},F_{4,1},1,2,y_1,\ldots,y_6)\in X_{D_6},
\] and 
\[
S:=(F_{1,1},F_{2,1},F_{3,1},F_{4,1},y_1,\ldots,y_4).
\]

We follow four straightforward steps based on Definition \ref{def:frieze-polynomial}, replacing \(f_{C_{\Delta}, i}\) with \(f_i^{\Delta}\) for notational simplicity:

\begin{itemize}
    \item [{\it Step (a).}] For $f_1^{D_4}$, we have
    \[
    f_1^{D_4}(S)=F_{1,1}y_1-1-F_{3,1}.
    \]
    Recalling that
    \[
    0=f_1^{D_6}(F_{1,1},F_{2,1},F_{3,1},F_{4,1},1,2,y_1,\ldots,y_6)
    =F_{1,1}y_1-1-F_{3,1},
    \]
    we see also $f_1^{D_4}(S)= 0$.
\bigskip
    \item [{\it Step (b).}] For $f_2^{D_4}$, we have
    \[
    f_2^{D_4}(S)=F_{2,1}y_2-1-F_{3,1},
    \]
    which is exactly equal to
    \[
    f_2^{D_6}(F_{1,1},F_{2,1},F_{3,1},F_{4,1},1,2,y_1,\ldots,y_6),
    \]
    which is zero.
    \item [{\it Step (c).}] For $f_3^{D_4}$, we have
    \[
    f_3^{D_4}(S)=F_{3,1}y_3-F_{1,1}F_{2,1}-F_{4,1},
    \]
    which is exactly equal to
    \[
    f_3^{D_6}(F_{1,1},F_{2,1},F_{3,1},F_{4,1},1,2,y_1,\ldots,y_6),
    \]
    which is zero.
    \item [{\it Step (d).}] For $f_4^{D_4}$, we have
    \[
    f_4^{D_4}(S)=F_{4,1}y_4-F_{3,1}-1.
    \]
    We also have
    \[
    0=f_3^{D_6}(F_{1,1},F_{2,1},F_{3,1},F_{4,1},1,2,y_1,\ldots,y_6)
    =F_{4,1}y_4-F_{3,1}-F_{5,1}.
    \]
    Since $F_{5,1}=1$, we conclude that $f_4^{D_4}(S)=0$, and so we are also done in this case.
    All these four steps prove our claim.

    Now for the existence such $F$, note that, $F$ is generated by the second column of 
 the mesh frieze $F'$,  where $F'$ is  generated by  
$z_5$ appending by one 1. 
To see this, using \cref{FormulaD6},  we can see simply the second column of $F'$ has the fifth entry equal to one and the sixth entry equal to $2$:
\[
\begin{array}{clc}
\hline
\text{Step} & \text{Computation} & \text{Result}\\
\hline
(i) &
(F'_{1,1}=4)F'_{1,2}=1+(F'_{3,1}=7)
& F'_{1,2}=2 \\[0.6ex]
(ii) &
(F'_{2,1}=4)F'_{2,2}=1+(F'_{3,1}=7)
& F'_{2,2}=2 \\[0.6ex]
(iii) &
(F'_{3,1}=7)F'_{3,2}
=1+F'_{1,2}F'_{2,2}(F'_{4,1}=5)
& F'_{3,2}=3 \\[0.6ex]
(iv) &
(F'_{4,1}=5)F'_{4,2}
=1+F'_{3,2}(F'_{5,1}=3)
& F'_{4,2}=2 \\[0.6ex]
(v) &
(F'_{5,1}=3)F'_{5,2}
=1+F'_{4,2}(F'_{6,1}=1)
& F'_{5,2}=1 \\[0.6ex]
(vi) &
(F'_{6,1}=1)F'_{6,2}
=1+F'_{5,2}
& F'_{6,2}=2 \\
\hline
\end{array}
\]

\end{itemize}
\item [(ii)]
Let \(F_{1,1}=1=F_{j,1}\) for some \(j\neq 1\). Then each of columns 1 and \(j\) of \eqref{F}, after deleting the last entry, must belong to the set
$\{z_1,z_2,z_3,z_4,z_5\}$. Since \(z_1\) already has an entry equal to one and \(\mathrm{NO}(F)=2\), this case is  not possible. Moreover, the case \(z_5\) is also impossible. Indeed, as we saw at the end of the previous part, \(F'\) already has an entry equal to one in the fifth row, namely \(F'_{5,2}=1\).

Now suppose that the first column corresponds to \(z_4\). We show that \(j=3\) and that the third column corresponds to \(z_2\). This can be seen by applying \cref{FormulaD6} twice:

\[
\begin{array}{clc}
\hline
\text{Step} & \text{Computation} & \text{Result}\\
\hline
(i) &
(F_{1,1}=2)F_{1,2}=1+(F_{3,1}=7)
& F_{1,2}=4 \\[0.6ex]
(ii) &
(F_{2,1}=2)F_{2,2}=1+(F_{3,1}=7)
& F_{2,2}=4 \\[0.6ex]
(iii) &
(F_{3,1}=7)F_{3,2}
=1+F_{1,2}F_{2,2}(F_{4,1}=3)
& F_{3,2}=7 \\[0.6ex]
(iv) &
(F_{4,1}=3)F_{4,2}
=1+F_{3,2}(F_{5,1}=2)
& F_{4,2}=5 \\[0.6ex]
(v) &
(F_{5,1}=2)F_{5,2}
=1+F_{4,2}(F_{6,1}=1)
& F_{5,2}=3 \\[0.6ex]
(vi) &
(F_{6,1}=1)F_{6,2}
=1+F_{5,2}
& F_{6,2}=4 \\
\hline
\end{array}
\]
\[
\begin{array}{clc}
\hline
\text{Step} & \text{Computation} & \text{Result}\\
\hline
(i) &
(F_{1,2}=4)F_{1,3}=1+(F_{3,2}=7)
& F_{1,3}=2 \\[0.6ex]
(ii) &
(F_{2,2}=4)F_{2,3}=1+(F_{3,2}=7)
& F_{2,3}=2 \\[0.6ex]
(iii) &
(F_{3,2}=7)F_{3,3}
=1+F_{1,3}F_{2,3}(F_{4,2}=5)
& F_{3,3}=3 \\[0.6ex]
(iv) &
(F_{4,2}=5)F_{4,3}
=1+F_{3,3}(F_{5,2}=3)
& F_{4,3}=2 \\[0.6ex]
(v) &
(F_{5,2}=3)F_{5,3}
=1+F_{4,3}(F_{6,2}=4)
& F_{5,3}=3 \\[0.6ex]
(vi) &
(F_{6,2}=4)F_{6,3}
=1+F_{5,3}
& F_{6,3}=1 \\
\hline
\end{array}
\]
Moreover, simply  using \cref{FormulaD6}, if the first column correspond to $z_3$. Then it  is purely periodic of pure period $3$: 
\[
\begin{tikzcd}[row sep=.015in, column sep=.1in]
2 & 2 & 4 & 2 & 2 & 4 \\
2 & 2 & 4 & 2 & 2 & 4 \\
3 & 7 & 7 & 3 & 7 & 7 \\
5 & 3 & 5 & 5 & 3 & 5 \\
2 & 2 & 8 & 2 & 2 & 8 \\
1 & 3 & 3 & 1 & 3 & 3
\end{tikzcd}
\]
 This proves (ii). 
 For readers interested in viewing all the columns of a mesh frieze of type \(D_6\), we have provided the code in \cite{NazemianGitHubE6}, where one only needs to enter the first column.

\end{itemize}

\end{proof}
From what we proved  above, we conclude that: 

\begin{corollary} \label{cor:D6}
     There are exactly $21$ non unitary  mesh friezes for $D_6$, like $F$,  such that  $ F_{i, j} = 1$, for some $i, j$. In each  case  $\mathrm{NO} (F) = 2$.
\end{corollary}

\begin{remark} \label[remark]{rem:D6zero}
By \cite{FP16} there are $695$ mesh friezes of type $D_6$, and there are $672$
unitary ones  of type $D_6$. Hence there are exactly $695-672-21=2$ non-unitary mesh friezes of type
$D_6$ without an entry equal to $1$: the mesh frieze of Example \ref{ex:D6periodic} and its associated
mesh frieze (obtained by interchanging the first two columns). In particular, every non-unitary mesh
frieze $F$ of type $D_6$ satisfies $\NO(F)\in\{0,2\}$.
\end{remark}

\section{Mesh friezes of type $E_6$}\label{sec:E6}

We begin this section by presenting the essential symmetry of mesh friezes of type \(E_6\). In the course of the proof, the automorphism \(G=\tau^{-1}[1]\) defined in \eqref{eq:G} will become explicit.

\begin{lemma}[Symmetry for $E_6$]\label [lemma]{lem:sym}
Every mesh frieze $F$ of type $E_6$ satisfies, for all $j$,
\[
F_{1,j+7}=F_{1,j},\quad F_{4,j+7}=F_{4,j},\quad F_{6,j+5}=F_{2,j},\quad F_{5,j+6}=F_{3,j},\quad
F_{2,j+9}=F_{6,j},\quad F_{3,j+8}=F_{5,j}.
\]
In each of these identities the two positions correspond to the same indecomposable object of
$\C(E_6)$.
\end{lemma}

\begin{proof}
Let $\sigma$ be the non-trivial automorphism of \eqref{E6}, such that, $\sigma(1)=1$, $\sigma(4)=4$,
$\sigma(2)=6$, $\sigma(6)=2$, $\sigma(3)=5$ and $\sigma(5)=3$.  Recall that  vertices of the
Auslander--Reiten quiver $\Z E_6$ of $\D^b(\kk Q)$ are the pairs $(j,k)$ with $j\in\Z$ and
$k \in\{1,\dots,6\}$. 
Column \(0\) consists of the projective modules, so \((0,k)\) corresponds to \(P_k\). By our convention in \Cref{sec:conventions}, the orientation of a graph of type \(E_6\) is given by 

{\small     
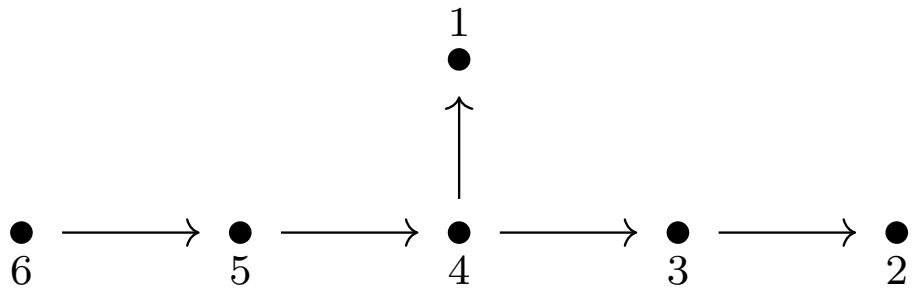
\hspace{4cm}    \begin{tikzcd}
            & & \overset{1}{\bullet}  \\
             \underset{6}{\bullet} \arrow[r, ->] & \underset{5}{\bullet} \arrow[r, ->] & \underset{4}{\bullet} \arrow[r, ->] \arrow[u, ->]& \underset{3}{\bullet} \arrow[r, ->] &
            \underset{2}{\bullet}
        \end{tikzcd} }

\begin{itemize}
    \item [{\it Step (a).}] We have $[1](0,k)=(s_k,\sigma (k))$ with $(s_1,\dots,s_6)=(6,4,5,6,7,8)$. 

 {Proof}: To see
this, recall that $[1](0,k)=P_k[1]$.  We have
\[
\dimv P_1=e_1,\quad \dimv P_2=e_2,\quad \dimv P_3=e_2+e_3,\quad \dimv P_4=e_1+e_2+e_3+e_4,
\]
\[
\dimv P_5=\dimv P_4+e_5,\quad \dimv P_6=\dimv P_5+e_6 .
\]
Knitting with $\dimv(j+1,m)=\sum_{(j',k')\to(j+1,m)}\dimv(j',k')-\dimv(j,m)$ gives the following
classes. Entries are written $d_1d_2d_3d_4d_5d_6$, and $\bar 1$ stands for $-1$:
\[
\begin{array}{c|cccccc}
 j & k=1 & k=2 & k=3 & k=4 & k=5 & k=6\\\hline
 0 & 100000 & 010000 & 011000 & 111100 & 111110 & 111111\\
 1 & 011100 & 001000 & 101100 & 112210 & 112211 & 001100\\
 2 & 101110 & 100100 & 111210 & 212321 & 101210 & 100110\\
 3 & 111211 & 011110 & 112221 & 112321 & 111221 & 011111\\
 4 & 001110 & 101111 & 101211 & 101221 & 001111 & 0\bar10000\\
 5 & 100111 & 000100 & 000110 & 000111 & 0\bar1\bar1000 & \cdot\\
 6 & \bar100000 & 000010 & 000011 & \bar1\bar1\bar1\bar100 & \cdot & \cdot\\
 7 & \cdot & 000001 & \bar1\bar1\bar1\bar1\bar10 & \cdot & \cdot & \cdot\\
 8 & \cdot & \bar1\bar1\bar1\bar1\bar1\bar1 & \cdot & \cdot & \cdot & \cdot
\end{array}
\]
The vertices with class $-\dimv P_k$ are those of $P_k[1]$:
\[
P_1[1]=(6,1),\ P_2[1]=(4,6),\ P_3[1]=(5,5),\ P_4[1]=(6,4),\ P_5[1]=(7,3),\ P_6[1]=(8,2),
\]
which proves Step 1.

\item [{\it Step (b).}]   $[1](j,k)=(j+ s_k,\sigma (k))$ for all
$(j,k)$.

 {Proof}:  $[1]$ commutes with $\tau^{-1}$, so
\[
[1](j,k)=[1]\bigl(\tau^{-j}(0,k)\bigr)=\tau^{-j}[1](0,k)=\tau^{-j}(s_k, \sigma (k))=(j+s_k \sigma (k)).
\]
\end{itemize}

By Steps 1 and 2, $G(j,k)=\tau^{-1}[1](j,k)=(j+s_k+1,\sigma (k))$. Since $G$ is isomorphic to the
identity functor on $\C(E_6)$, the vertices $(j,k)$ and $(j+s_k+1,\sigma (k))$ correspond to the same
indecomposable object of $\C(E_6)$, and $F(G (X))=F(X)$ for every mesh frieze $F$. Writing this out
for $k=1,\dots,6$ gives the six identities claimed in the lemma.
\end{proof}

For $i=1,\dots,5$ let $\hat z_i$ be the column obtained from $z_i$  (see Section \ref{sec:D6} ) by inserting a $1$ as second
entry, that is,
\begin{align*}
\hat z_1 & =(2,1,2,3,2,1)^T,\ \hat z_2=(2,1,2,3,2,3)^T,\ \hat z_3=(2,1,2,3,5,2)^T, \\
\hat z_4 & =(2,1,2,7,3,2)^T,\quad \hat z_5=(4,1,4,7,5,3)^T,
\end{align*}

and let $F_i$ be the mesh frieze of type $E_6$ with first column $\hat z_i$.

\begin{lemma}\label[lemma]{lem:E6orbits}
\begin{enumerate}
\item[\textup{(i)}] The sixth column of $F_5$ is $\hat z_1$; hence $(F_1)_{i,j}=(F_5)_{i,j+5}$ for all
$i,j$.
\item[\textup{(ii)}] The seventh column of $F_4$ is $\hat z_2$; hence $(F_2)_{i,j}=(F_4)_{i,j+6}$
for all $i,j$.
\item[\textup{(iii)}] The eighth column of $F_3$ is $\hat z_3$; hence $F_3$ is purely periodic of
pure period $7$.
\end{enumerate}
\end{lemma}

\begin{proof}
In each case, the second statement follows from the first, since the array $(F_{i,j+s})_{i,j}$ is again a mesh frieze of type $E_6$, and a mesh frieze is determined by a single column. Each part is proved by computing the necessary columns of the relevant mesh frieze using \cref{FormulaE6}, although \Cref{lem:sym} can be used to reduce the amount of computation considerably. For example, the first and fourth rows have period $7$.
Beside this one can also use the code provided in \cite{NazemianGitHubE6}. 

(i) Let $F=F_5$. The forward recursion, starting from $\hat z_5=(4,1,4,7,5,3)^T$, gives the first
five columns
\[
\begin{tikzcd}[row sep=.015in, column sep = .1in]
4 & 2 & 7 & 2 & 4 \\
1 & 5 & 2 & 2 & 5 \\
4 & 9 & 3 & 9 & 4 \\
7 & 13 & 13 & 7 & 7 \\
5 & 8 & 5 & 3 & 5 \\
3 & 3 & 2 & 2 & 3
\end{tikzcd}
\]
and then $F_{1,6}=\frac{1+7}{4}=2$, $F_{2,6}=\frac{1+4}{5}=1$,
$F_{3,6}=\frac{1+1\cdot 7}{4}=2$ and $F_{4,6}=\frac{1+2\cdot 2\cdot 5}{7}=3$. By \Cref{lem:sym},
$F_{6,6}=F_{2,1}=1$ and $F_{5,6}= \frac{1+3\cdot 3}{5}=2$.  

(ii) Let $F=F_4$. The forward recursion, starting from $\hat z_4=(2,1,2,7,3,2)^T$, gives the first
six columns
\[
\begin{tikzcd}[row sep=.015in, column sep = .1in]
2 & 4 & 5 & 5 & 4 & 2 \\
1 & 3 & 4 & 2 & 4 & 3 \\
2 & 11 & 7 & 7 & 11 & 2 \\
7 & 19 & 24 & 19 & 7 & 3 \\
3 & 13 & 13 & 3 & 5 & 2 \\
2 & 7 & 2 & 2 & 3 & 1
\end{tikzcd}
\]
and the backward recursion gives column $0$ as $(2,3,2,3,5,2)^T$. By \Cref{lem:sym},
$F_{1,7}=F_{1,0}=2$, $F_{4,7}=F_{4,0}=3$, $F_{5,7}=F_{3,1}=2$ and $F_{6,7}=F_{2,2}=3$, and the forward
recursion gives $F_{2,7}=\frac{1+2}{3}=1$ and $F_{3,7}=\frac{1+1\cdot 3}{2}=2$. Hence the seventh
column of $F_4$ is $(2,1,2,3,2,3)^T=\hat z_2$.

(iii) Let $F=F_3$. The forward recursion, starting from $\hat z_3=(2,1,2,3,5,2)^T$, gives the
first eight columns
\[
\begin{tikzcd}[row sep=.015in, column sep = .1in]
2 & 2 & 9 & 3 & 9 & 2 & 2 & 2 \\
1 & 3 & 2 & 4 & 4 & 2 & 3 & 1 \\
2 & 5 & 7 & 15 & 7 & 5 & 2 & 2 \\
3 & 17 & 26 & 26 & 17 & 3 & 3 & 3 \\
5 & 7 & 15 & 7 & 5 & 2 & 2 & 5 \\
2 & 4 & 4 & 2 & 3 & 1 & 3 & 2
\end{tikzcd}
\]
so the eighth column is $\hat z_3$, (this is also predicted by \Cref{lem:sym}). 

\end{proof}

\begin{proposition}\label[proposition]{prop:E6}
Let $F$ be a non-unitary mesh frieze of type $E_6$ that has an entry equal to $1$. Then $F$ is an
associated mesh frieze of $F_3$, $F_4$ or $F_5$, and $\NO(F)=2$. There are exactly $35$ such mesh
friezes: $14$ associated with $F_5$ (among them $F_1$), $14$ associated with $F_4$ (among them
$F_2$), and $7$ associated with $F_3$.
\end{proposition}

\begin{proof}
By  
\cite[Corollary~5.8] {BFGST21}, every
entry of $F$ equal to $1$ lies in row $2$ or in row $6$. If $F_{6,j}=1$, then $F_{2,j-5}=1$ by
\Cref{lem:sym}. Hence, after replacing $F$ by an associated mesh frieze, we may assume
$F_{2,1}=1$. Let $F'$ be the mesh frieze of type $D_5$ whose first column is obtained by deleting
$F_{2,1}$. 
\Cref{prop:reduction}, particular part,  gives
$\NO(F)=\NO(F')+1$. As $F$ is not unitary, neither is $F'$, so by \Cref{lem:D4D5}\,(ii) the first
column of $F'$ is one of $z_1,\dots,z_5$ and $\NO(F')=1$. Thus $F\in\{F_1,\dots,F_5\}$ and
$\NO(F)=2$.

By \Cref{lem:E6orbits}, \(F_1\) is associated with \(F_5\), \(F_2\) is associated with \(F_4\), and \(F_3\) has pure period \(7\).

Since \(\NO(F_4)=2=\NO(F_5)\), it follows from \Cref{lem:E6orbits} and \Cref{lem:periodicity} that neither \(F_4\) nor \(F_5\) can be purely periodic, and that neither can be associated with the other or with \(F_3\).

This gives a total of \(14+14+7=35\) mesh friezes.

\end{proof}

\begin{remark}\label[remark]{rem:E6zero}
There are $868$ mesh friezes of type $E_6$ \cite [Appendix B: Counting friezes in type $E_6$]{BFGST21} and $833$ unitary ones 
\cite [Table 3]{FominZelevinsky2003} of 
type $E_6$, so all $35$ non-unitary mesh friezes of type $E_6$ have an entry equal to $1$ and are
described in \Cref{prop:E6}.

\end{remark}

The arrays of $F_1,\dots,F_5$ with $14$ columns are as follows. Readers interested in the code are referred to  \cite{NazemianGitHubE6}.

\noindent$F_1$ (first column $\hat z_1$):
\[
\begin{tikzcd}[row sep=.015in, column sep = .1in]
2 & 2 & 4 & 2 & 7 & 2 & 4 & 2 & 2 & 4 & 2 & 7 & 2 & 4 \\
1 & 3 & 2 & 2 & 3 & 3 & 2 & 2 & 3 & 1 & 5 & 2 & 2 & 5 \\
2 & 5 & 3 & 5 & 8 & 5 & 3 & 5 & 2 & 4 & 9 & 3 & 9 & 4 \\
3 & 7 & 7 & 13 & 13 & 7 & 7 & 3 & 7 & 7 & 13 & 13 & 7 & 7 \\
2 & 4 & 9 & 3 & 9 & 4 & 2 & 5 & 3 & 5 & 8 & 5 & 3 & 5 \\
1 & 5 & 2 & 2 & 5 & 1 & 3 & 2 & 2 & 3 & 3 & 2 & 2 & 3
\end{tikzcd}
\]
$F_2$ (first column $\hat z_2$):
\[
\begin{tikzcd}[row sep=.015in, column sep = .1in]
2 & 2 & 4 & 5 & 5 & 4 & 2 & 2 & 2 & 4 & 5 & 5 & 4 & 2 \\
1 & 3 & 2 & 2 & 7 & 2 & 2 & 3 & 1 & 3 & 4 & 2 & 4 & 3 \\
2 & 5 & 3 & 13 & 13 & 3 & 5 & 2 & 2 & 11 & 7 & 7 & 11 & 2 \\
3 & 7 & 19 & 24 & 19 & 7 & 3 & 3 & 7 & 19 & 24 & 19 & 7 & 3 \\
2 & 11 & 7 & 7 & 11 & 2 & 2 & 5 & 3 & 13 & 13 & 3 & 5 & 2 \\
3 & 4 & 2 & 4 & 3 & 1 & 3 & 2 & 2 & 7 & 2 & 2 & 3 & 1
\end{tikzcd}
\]
$F_3$ (first column $\hat z_3$):
\[
\begin{tikzcd}[row sep=.015in, column sep = .1in]
2 & 2 & 9 & 3 & 9 & 2 & 2 & 2 & 2 & 9 & 3 & 9 & 2 & 2 \\
1 & 3 & 2 & 4 & 4 & 2 & 3 & 1 & 3 & 2 & 4 & 4 & 2 & 3 \\
2 & 5 & 7 & 15 & 7 & 5 & 2 & 2 & 5 & 7 & 15 & 7 & 5 & 2 \\
3 & 17 & 26 & 26 & 17 & 3 & 3 & 3 & 17 & 26 & 26 & 17 & 3 & 3 \\
5 & 7 & 15 & 7 & 5 & 2 & 2 & 5 & 7 & 15 & 7 & 5 & 2 & 2 \\
2 & 4 & 4 & 2 & 3 & 1 & 3 & 2 & 4 & 4 & 2 & 3 & 1 & 3
\end{tikzcd}
\]
$F_4$ (first column $\hat z_4$):
\[
\begin{tikzcd}[row sep=.015in, column sep = .1in]
2 & 4 & 5 & 5 & 4 & 2 & 2 & 2 & 4 & 5 & 5 & 4 & 2 & 2 \\
1 & 3 & 4 & 2 & 4 & 3 & 1 & 3 & 2 & 2 & 7 & 2 & 2 & 3 \\
2 & 11 & 7 & 7 & 11 & 2 & 2 & 5 & 3 & 13 & 13 & 3 & 5 & 2 \\
7 & 19 & 24 & 19 & 7 & 3 & 3 & 7 & 19 & 24 & 19 & 7 & 3 & 3 \\
3 & 13 & 13 & 3 & 5 & 2 & 2 & 11 & 7 & 7 & 11 & 2 & 2 & 5 \\
2 & 7 & 2 & 2 & 3 & 1 & 3 & 4 & 2 & 4 & 3 & 1 & 3 & 2
\end{tikzcd}
\]
$F_5$ (first column $\hat z_5$):
\[
\begin{tikzcd}[row sep=.015in, column sep = .1in]
4 & 2 & 7 & 2 & 4 & 2 & 2 & 4 & 2 & 7 & 2 & 4 & 2 & 2 \\
1 & 5 & 2 & 2 & 5 & 1 & 3 & 2 & 2 & 3 & 3 & 2 & 2 & 3 \\
4 & 9 & 3 & 9 & 4 & 2 & 5 & 3 & 5 & 8 & 5 & 3 & 5 & 2 \\
7 & 13 & 13 & 7 & 7 & 3 & 7 & 7 & 13 & 13 & 7 & 7 & 3 & 7 \\
5 & 8 & 5 & 3 & 5 & 2 & 4 & 9 & 3 & 9 & 4 & 2 & 5 & 3 \\
3 & 3 & 2 & 2 & 3 & 1 & 5 & 2 & 2 & 5 & 1 & 3 & 2 & 2
\end{tikzcd}
\]

\section{Proof of \Cref{thm:main}}\label{sec:proof}

\begin{lemma}\label[lemma]{lem:hasone}
Every mesh frieze of type $E_7$ has an entry equal to $1$.
\end{lemma}

\begin{proof}
There are exactly $4400$ mesh friezes of type $E_7$ \cite{Zha25}. Comparing this
with \cite[Remark~6.21]{GM22}, every mesh frieze of type $E_7$ has an entry equal to $1$.
\end{proof}

\begin{lemma}\label[lemma]{lem:rows}
Let $F$ be a non-unitary mesh frieze of type $E_7$. Then $F$ has an entry equal to $1$ in row $2$
or in row $7$.
\end{lemma}

\begin{proof}
By \Cref{lem:hasone}, $F$ has an entry equal to $1$, say in row $k$. It follows from \cite[Corollary 5.8]{BFGST21} that $k\in\{2,6,7\}$.
Suppose that $k = 6$. After replacing $F$ with an associated mesh frieze if necessary, we can assume that $F_{6,1}=1$. Then, by the last relation in \cref{FormulaE7}, we have
\[
F_{7,10}F_{7,1}=2,
\]
which implies that either $F_{7,10}=1$ or $F_{7,1}=1$.
\end{proof}

\begin{proof}[Proof of \Cref{thm:main}]
By Definition \ref{def:NO}, $\NO(F)=7$ if and only if $F$ is unitary. Let $F$ be a non-unitary mesh frieze of
type $E_7$. By \Cref{lem:rows}, after replacing $F$ by an associated mesh frieze, we may assume
that $F_{k,1}=1$ with $k\in\{2,7\}$. Let $F'$ be the mesh frieze of type $\Delta'=E_7\setminus\{k\}$
whose first column is obtained by deleting $F_{k,1}$ from the $k$-th column of \eqref{F}; thus $\Delta'=D_6$ if $k=2$ (after
relabelling $1,3,4,5,6,7$ as $1,\dots,6$), and $\Delta'=E_6$ if $k=7$. By \Cref{prop:reduction},
\[
\NO(F)=\NO(F')+1 .
\]
In particular $F'$ is not unitary, since otherwise $\NO(F)=7$. If $F'$ has no entry equal to $1$,
then $\NO(F')=0$. Otherwise $\NO(F')=2$, by \Cref{cor:D6} if $k=2$ and by \Cref{prop:E6} if $k=7$.
Hence $\NO(F)\in\{1,3\}$.
\end{proof}

\begin{corollary}\label{cor:nonperiodic}
No non-unitary mesh frieze of type $E_7$ is purely periodic.
\end{corollary}

\begin{proof}
Let $F$ be a non-unitary mesh frieze of type $E_7$ and suppose that $F$ is purely  periodic of pure period
$p$. By \Cref{lem:periodicity}, $p$ divides $P_{E_7}=10$, and $p\neq1$ since $F$ has an entry
equal to $1$ (\Cref{lem:hasone}). Hence $p\in\{2,5\}$. The set of objects $X$ with $F(X)=1$ is
invariant under $\tau^p$, and every $\tau^p$-orbit in $\ind\C(E_7)$ has exactly $10/p\in\{5,2\}$
elements, since every row of the array is a $\tau$-orbit with $10$ elements. Hence $10/p$ divides
$\NO(F)\in\{1,3\}$, which is impossible.
\end{proof}

In \cite[Remark 5.10]{BFGST21}, it was stated that the 240 non-unitary mesh friezes of \(E_7\) arise from \(D_6\). However, our results show that this is not the case. In the final example, we provide an explicit counterexample, thereby correcting the statement in \cite[Remark 5.10]{BFGST21}:

\begin{example}\label{ex:twoD6}

 There exists mesh friezes of $E_7$ with no entry equal to one in the second row and so it cannot have arisen from a mesh frieze of type $D_6$. Consider the following 

\[
\begin{array}{cccccccccc}
2 & 4 & 2 & 7 & 2 & 9 & 3 & 9 & 2 & 7 \\
3 & 2 & 2 & 3 & 3 & 2 & 4 & 4 & 2 & 3 \\
5 & 3 & 5 & 8 & 5 & 7 & 15 & 7 & 5 & 8 \\
7 & 7 & 13 & 13 & 17 & 26 & 26 & 17 & 13 & 13 \\
4 & 9 & 3 & 22 & 7 & 15 & 7 & 22 & 3 & 9 \\
5 & 2 & 5 & 9 & 4 & 4 & 9 & 5 & 2 & 5 \\
1 & 3 & 2 & 5 & 1 & 5 & 2 & 3 & 1 & 6
\end{array}
\]

   which is arising from $E_6$ not $D_6$, we also refer to  \cref{FormulaE7} or simply  \cite{NazemianGitHubE6} for calculation.

\end{example}

\subsection*{Acknowledgments}
This research was funded in whole or in part by the Austrian Science Fund (FWF) [Grant DOI 10.55776/P36742.] Work of E.F.~was supported by EPSRC grant EP/W007509/1. The authors would like to thank Prof.~Gundolf Haase for his helpful advice on C++ programming.

\section*{Declaration of AI assistance}

During the preparation of this paper, the authors did not use any form of AI in mathematical proofs.  C++ programming was used to gain a better understanding of friezes. The project was carried out through face-to-face discussions at the University of Graz.


\providecommand{\bysame}{\leavevmode\hbox to3em{\hrulefill}\thinspace}
\providecommand{\MR}{\relax\ifhmode\unskip\space\fi MR }
\providecommand{\MRhref}[2]{%
  \href{http://www.ams.org/mathscinet-getitem?mr=#1}{#2}
}
\providecommand{\href}[2]{#2}

\end{document}